\documentclass{amsart}
\usepackage[T1]{fontenc}
\usepackage{lmodern,amssymb,mathtools,enumitem,microtype,needspace}
\UseMicrotypeSet[expansion]{basictext}
\usepackage{tikz}
\usetikzlibrary{arrows.meta,calc,positioning}
\usepackage[section]{placeins}
\usepackage[colorlinks,linkcolor=blue,citecolor=blue,urlcolor=blue,unicode]{hyperref}
\hypersetup{pdftitle={The Erd\H{o}s--Szekeres Conjecture up to a Polynomial Factor},
 pdfauthor={Yifan Hu, Guokuan Shao, Guozhen Shen},
 pdfsubject={A logarithmic error term in the exponent}}
\numberwithin{equation}{section}
\newtheorem{maintheorem}{}

\newtheorem{theorem}{Theorem}[section]

\newtheorem{lemma}[theorem]{Lemma}
\theoremstyle{definition}
\newtheorem{definition}[theorem]{Definition}
\newcommand\ES{\mathrm{ES}}
\newcommand\Z{\mathbb Z}
\newcommand\U{\mathcal U}
\newcommand\HH{\mathcal H}
\newcommand\LL{\mathcal L}
\newcommand\N{\mathcal N}
\newcommand\C{C}
\newcommand\F{\mathcal F}

\newcommand\G{\mathcal G}
\newcommand\K{\mathcal K}
\newcommand\OO{\widetilde\Omega}
\newcommand\norm[1]{\lVert #1\rVert_\infty}
\newcommand\card[1]{\lvert #1\rvert}
\newcommand\lr{LR}
\newcommand\rl{RL}
\newcommand\poly[1]{(#1+2)^{O(1)}}
\DeclareMathOperator{\dens}{dens}
\definecolor{diagramRegion}{HTML}{CEDFDA}
\definecolor{diagramFocus}{HTML}{9E8EB8}
\tikzset{
  proof diagram/.style={font=\small,line cap=round,line join=round},
  proof line/.style={black,line width=.55pt},
  proof axis/.style={black,line width=.45pt,->,>=stealth},
  proof guide/.style={black!68,line width=.4pt,densely dotted},
  proof cut/.style={black,line width=.45pt,dash pattern=on 2.5pt off 1.75pt}
}
\setlist[enumerate,1]{label=\textup{(\arabic*)},ref={(\arabic*)},leftmargin=2em,topsep=4pt,itemsep=2pt,parsep=0pt}
\allowdisplaybreaks[1]
\title[The Erd\H{o}s--Szekeres conjecture up to a polynomial factor]{The Erd\H{o}s--Szekeres Conjecture\\ up to a Polynomial Factor}

\author{Yifan Hu}
\address[Yifan Hu]{School of Philosophy\\
Wuhan University\\
No. 299 Bayi Road\\
Wuhan\\
Hubei Province 430072\\
People's Republic of China}
\email{djfrankyifanhu@outlook.com}

\author{Guokuan Shao}
\address[Guokuan Shao]{School of Mathematics (Zhuhai)\\
Sun Yat-sen University\\
No. 2 Daxue Road\\
Zhuhai\\
Guangdong Province 519082\\
People's Republic of China}
\email{shaogk@mail.sysu.edu.cn}

\author{Guozhen Shen}
\address[Guozhen Shen]{Department of Philosophy (Zhuhai)\\
Sun Yat-sen University\\
No. 2 Daxue Road\\
Zhuhai\\
Guangdong Province 519082\\
People's Republic of China}
\email{shen\_guozhen@outlook.com}

\thanks{Guokuan Shao was partially supported by National Key R\&D Program of China grant number 2024YFA1015200
and National Natural Science Foundation of China grant number 12471082. Guozhen Shen was partially
supported by National Natural Science Foundation of China grant number 12671003.}



\begin{document}
\begin{abstract}
Let $\mathrm{ES}(n)$ denote the smallest integer such that every set of $\mathrm{ES}(n)$
points in the plane in general position contains $n$ points in convex position.
Erd\H{o}s and Szekeres conjectured in 1935 that $\mathrm{ES}(n)=2^{n-2}+1$
and proved the corresponding lower bound in 1960. In this article, we prove that
\[
\mathrm{ES}(n)\leqslant2^{n+O(\log n)},
\]
thereby establishing the conjecture up to a polynomial factor.
\end{abstract}
\maketitle

\section{Introduction}\label{HSS001}
For $n\geqslant3$, let $\mathrm{ES}(n)$ denote the smallest integer such that every set of $\mathrm{ES}(n)$
points in the plane in general position contains $n$ points in convex position.
Here, a set of points is said to be \emph{in general position} if no three of its points are collinear,
and \emph{in convex position} if every point is a vertex of its convex hull.
The problem of determining $\ES(n)$ is known as the \emph{happy ending problem}.

Erd\H{o}s and Szekeres~\cite{ES35} conjectured that $\ES(n)=2^{n-2}+1$.
Their cup--cap theorem and their subsequent construction~\cite{ES60} yield
\[
2^{n-2}+1\leqslant\ES(n)\leqslant\binom{2n-4}{n-2}+1.
\]
Throughout this article, all logarithms are to base two.
A breakthrough on the upper bound was achieved by Suk~\cite{Suk},
who proved, by joining chains in different regions of the plane,
that $\log\ES(n)\leqslant n+O(n^{2/3}\log n)$.
Holmsen, Mojarrad, Pach, and Tardos~\cite{HMPT} reduced the error
term to $O(\sqrt{n\log n})$ by counting compatible chains in adjacent or alternating regions.
In our earlier paper~\cite{HSS}, we further reduced the error term to $O(n^{1/3})$.

For a nonempty finite set of points $P$, let $\chi(P)$ denote the maximum size of a subset of $P$ in convex position.
In this article, the following upper bound is established.

\begin{maintheorem}\label{HSS002}
There exists an absolute constant $C>0$ such that, for every nonempty
finite set $P$ of points in the plane in general position,
\[
                   \log|P|\leqslant\chi(P)+C\log(\chi(P)+2).
\]
Consequently, $\ES(n)\leqslant2^{n+O(\log n)}$ for all integers $n\geqslant3$.
\end{maintheorem}

For a nonempty subset $X$ of $P$, let $S(X)$ denote the sum of
the maximum lengths, measured in edges, of a cap and a cup in $X$.
By the ending-rank encoding used in~\cite{HSS}, the points of $X$
give rise to distinct lattice paths of length $S(X)$. Thus
$\log|X|\leqslant S(X)$. Our aim is to reduce the excess
$S(X)-\chi(P)$ by joining chains so as to obtain a cap and a cup
with common endpoints, whose union is in convex position.

In~\cite{HSS}, at each stage of the iteration we selected a large
family of paths of small width by recording their heights at
adaptively chosen positions. Applying the geometric reduction to
this family, we obtained a single subset of $X$ on which the excess
decreased by a fixed proportion. In the present proof we select
steps of the original paths once and keep these selections throughout
the iteration. We allow the subset obtained at each stage to depend
on the point and on the selection made at that point. The key
observation is that it suffices to count the distinct subsets arising
from selected paths whose heights are close at every time. This
local count, together with a geometric reduction based on three
alternating marks, enables us to reduce the error term in the bound
for $\log|P|$ from $O(\chi(P)^{1/3})$ to $O(\log(\chi(P)+2))$.

The article is organized as follows.
After introducing rank paths in Section~\ref{HSS003}, we
reduce the problem in Section~\ref{HSS007} to finding three
alternating marks (Lemma~\ref{HSS024}). Sections~\ref{HSS026}
and~\ref{HSS033} are devoted to selecting steps of the primary
paths and grouping nearby copies. In Section~\ref{HSS048}, we
establish the exchanges needed to join chains in
Section~\ref{HSS055}. We derive the resulting bounds in
Section~\ref{HSS068} and complete the proof of
Lemma~\ref{HSS024} in Section~\ref{HSS078}.
Finally, in Section~\ref{HSS089}, we iterate the reduction
to prove the~\ref{HSS002}.

\section{Preliminaries}\label{HSS003}

Fix a nonempty finite set $P$ of points in the plane in general
position. Choose a coordinate system in which the points of $P$
have distinct first coordinates. For $p=(\xi_p,\eta_p)$ and
$q=(\xi_q,\eta_q)$ write $p\prec q$ if $\xi_p<\xi_q$, and
$p\preccurlyeq q$ if $\xi_p\leqslant\xi_q$. We denote the slope of the line
through distinct points $p,q$ by $\theta(p,q)$ and call it a
\emph{secant slope} of $P$. For any linear order $<$, write $B<C$
if $p<q$ for every $p\in B$ and $q\in C$. We identify a point with
its singleton in such comparisons.

A chain $p_0\prec\cdots\prec p_k$ has \emph{length} $k$. It is a
\emph{cap} if its successive edge slopes strictly decrease, and a
\emph{cup} if they strictly increase. A chain of length zero or one
is both a cap and a cup. For $\varnothing\ne X\subseteq P$, let
$A(X)$ and $U(X)$ be the maximum lengths of a cap and a cup in $X$,
respectively. Put
\[
 \chi=\chi(P),\qquad S(X)=A(X)+U(X),\qquad E(X)=S(X)-\chi.
\]
The \emph{excess} $E(X)$ is always measured relative to the original
set $P$.

The slope of a chord of a chain is the weighted average of the
intervening slopes, with the horizontal lengths as weights.
Consequently, every edge of a cap has all the other vertices
strictly below its line, and all interior vertices of the cap lie
strictly above the chord joining its endpoints. The reverse statements
hold for cups. In particular,
\[
             A(X),U(X)\leqslant\chi(X)-1,\qquad S(X)\leqslant2\chi-2.
\]
A cap and a cup with common distinct endpoints form the upper and
lower boundaries of a convex polygon unless both consist of the same
edge. In either case their union is in convex position and its size
is the sum of their lengths.

A lattice path $V$ starts at $(0,0)$ and consists of unit east and
north steps, denoted by $E$ and $N$, respectively. The \emph{sign
word} $w$ of $V$ assigns $+1$ to an east step and $-1$ to a north
step. The \emph{time} and \emph{height} of a vertex $(i,j)$ are
$i+j$ and $i-j$, respectively. Thus at integer time $0\leqslant u\leqslant |V|$,
where $|V|$ is the number of steps, we have
\[
 H_V(u)=H_w(u)=\sum_{k=1}^u w_k,\qquad
 (i,j)=\left(\frac{u+H_V(u)}2,\frac{u-H_V(u)}2\right).
\]
We extend each height function constantly to all later integer times.
Then $|H_V(u)-H_V(u')|\leqslant |u-u'|$ for all nonnegative integers $u,u'$.
For a real function $f$ on a nonempty finite domain, or an eventually
constant sequence, put $\norm f=\max_u|f(u)|$. For words of possibly
different lengths set
\[
                 d_\infty(w,w')=\norm{H_w-H_{w'}}.
\]
The successive nonzero increments of the extended height function
recover the word, so this is a metric. All balls are closed.

We shall often read several paths together, allowing any of them to
pause. More precisely, a traversal of a path assigns to the successive
positions of a finite list integer times starting at zero and ending
at the length of the path, with successive differences zero or one.
If at every position the corresponding coordinates of two paths
$V,V'$ differ by at most $d$, then
\begin{equation}\label{HSS004}
                       \norm{H_V-H_{V'}}\leqslant2d.
\end{equation}
Indeed, suppose $|V|\geqslant |V'|$. For $0\leqslant u\leqslant |V|$ take a position
at which $V$ has time $u$, and let $u'$ be the time of $V'$ there.
If the two coordinate differences are $h,k$, then
$u-u'=h+k$ and $H_V(u)-H_{V'}(u')=h-k$. Hence
\[
 \begin{aligned}
 |H_V(u)-H_{V'}(u)|
 &\leqslant |h-k|+|H_{V'}(u')-H_{V'}(u)|\\
 &\leqslant |h-k|+|h+k|=2\max\{|h|,|k|\}\leqslant2d .
 \end{aligned}
\]
The equality follows by considering whether $h,k$ have the same
sign. Both heights are constant after time $|V|$.

Fix $\varnothing\ne X\subseteq P$ and write $A=A(X)$, $U=U(X)$.
For $p\in X$ and $\theta\in\mathbb R$, let $x_p(\theta)$ be the
maximum length of a cap in $X$ ending at $p$ whose last edge has
slope at least $\theta$. Define $z_p(\theta)$ similarly for a cup
whose last edge has slope at most $\theta$. For chains starting
at $p$, let $w_p(\theta)$ and $v_p(\theta)$ be the maximum lengths
of a cap whose first edge has slope at most $\theta$ and a cup
whose first edge has slope at least $\theta$, respectively.
Chains of length zero satisfy all four conditions. Put
\[
             y_p(\theta)=U-z_p(\theta),\qquad
             u_p(\theta)=A-w_p(\theta).
\]
We omit the argument when it is understood and indicate the set
by a superscript when necessary, as in $x_p^X(\theta)$.

As $\theta$ decreases, both coordinates of each of the
\emph{ending} and \emph{starting rank vertices}
\[
                      (x_p,y_p),\qquad (u_p,v_p)
\]
are nondecreasing. In either pair at most one coordinate changes
at a time. Indeed, a lower bound on a slope can start holding upon
reaching an incident slope, whereas an upper bound can cease to
hold only upon leaving it. Take the vertices at every secant slope
and in each complementary open interval, including the two unbounded
intervals. Join successive distinct vertices by unit steps and
complete each path from $(0,0)$ to $(A,U)$. This determines the
paths uniquely since $x_p=v_p=0$ above all secant slopes and
$z_p=w_p=0$ below them. For a singleton both paths consist of the origin.

Write $P_p^X$ for the ending path at $p$. This is the path given
by the ending-rank encoding in~\cite{HSS} (see also~\cite{MS,NY}).
We say that $p$ \emph{attains} $M$ at
$\theta$ in $X$ if $(x_p^X(\theta),y_p^X(\theta))=M$. The path
\emph{visits} all its vertices, including those inserted between
successive rank vertices.

Joining two caps at $p$ gives $x_p+w_p\leqslant A$, and joining two
cups gives $z_p+v_p\leqslant U$. Indeed, the slope inequalities at the
join are strict by general position whenever both chains have
positive length. Consequently $x_p\leqslant u_p$ and $v_p\leqslant y_p$.
For $p\prec q$ take $\theta=\theta(p,q)$. Appending $pq$ to a
chain ending at $p$, or prepending it to a chain starting at $q$,
gives
\begin{equation}\label{HSS005}
           x_p<x_q,\quad y_p>y_q,\qquad u_p<u_q,\quad v_p>v_q.
\end{equation}
The two ending vertices at this slope, called the \emph{secant
vertices} of $pq$, are incomparable in the coordinatewise order.
All vertices of a single path are comparable. Thus distinct points
give distinct paths. Choosing the positions of the east steps yields
\begin{equation}\label{HSS006}
                    |X|\leqslant\binom{S(X)}{A(X)}\leqslant2^{S(X)}.
\end{equation}
If $\chi<n$, we can extend all ending paths on $P$ to
$(n-2,n-2)$ by appending the same east and then north steps.
This proves the classical upper bound in the introduction and,
in particular, the existence of $\ES(n)$.

\section{The geometric reduction to alternating marks}\label{HSS007}

For two points $p\prec q$ in $X$, the secant vertices determine a
rectangle in the lattice. We first show that one can choose a row
and a column in each of these rectangles in a consistent manner.

A \emph{sweep} is a finite sequence of linear orders of the same set
in which each pair of points changes relative order at most once.
We say that the pair \emph{exchanges} when this change occurs. In a
sweep indexed from zero, row $r$ is the transition from order $r-1$
to order $r$. We write $p<_{\pi}q$ if $p$ precedes $q$ in $\pi$,
and $\pi|Z$ for the restriction of $\pi$ to $Z$.
For $1\leqslant r\leqslant U$, write $(k_r(p),r)$ for the endpoint of the $r$th
north step of $P_p^X$ and put $t_r(p)=k_r(p)+r$. We call $r$ the
\emph{row} of this step and $k_r(p)$ its \emph{level} or \emph{column}.

\begin{lemma}\label{HSS008}
There are two sweeps $\pi_0,\ldots,\pi_U$ and
$\sigma_0,\ldots,\sigma_A$ on $X$, each from $\prec$ to its reverse,
with the following property. If $p\prec q$ exchanges between
$\pi_{r-1}$ and $\pi_r$ and between $\sigma_s$ and $\sigma_{s+1}$,
then at $\theta=\theta(p,q)$ we have
\begin{equation}\label{HSS009}
   y_q<r\leqslant y_p,\qquad k_r(p)\leqslant x_p\leqslant s<x_q\leqslant k_r(q).
\end{equation}
\end{lemma}
\begin{proof}
Fix $0\leqslant j\leqslant U$. For $u\prec v$ in $X$ call the segment $uv$ \emph{forced} if
$y_u(\theta(u,v))\leqslant j$. Draw an arrow $p\to v$ whenever some
forced segment $uv$ with $u\preccurlyeq p\prec v$ passes on or above $p$.
For $p\prec q$ reverse the pair in $\pi_j$ exactly when a directed
path of arrows leads from $p$ to $q$.

To check that this is a linear order, take $p\prec q\prec r$.
Directed paths from $p$ to $q$ and from $q$ to $r$ concatenate.
Conversely, suppose a directed path leads from $p$ to $r$.
If it visits $q$, both $pq$ and $qr$ are reversed.
Otherwise consider its arrow $a\to b$
with $a\prec q\prec b$. Let $ub$ be the forced segment giving that
arrow. If $q$ lies below $ub$, then $q\to b$. If $q$ lies above it,
$uq$ is steeper than $ub$, hence forced by monotonicity of $y_u$, and still passes on or
above $a$. Thus $a\to q$. In either case the path gives a reversal
of $pq$ or $qr$ (Figure~\ref{HSS010}). These two implications
exclude both cyclic orders of a triple, proving transitivity.

\begin{figure}[htbp]
\centering
\begin{tikzpicture}[proof diagram,x=10mm,y=8mm]
\foreach \shiftx/\qy in {0/-.82,6.2/.88}{
 \begin{scope}[xshift=\shiftx cm]
 \draw[thin] (0,0)--(4.35,.38);
 \draw[proof guide] (1.1,-.62)--(1.1,.096) (2.8,\qy)--(2.8,.245);
 \fill (0,0) circle(1.4pt) node[left] {$u$};
 \fill (1.1,-.62) circle(1.4pt) node[below] {$a$};
 \fill (4.35,.38) circle(1.4pt) node[right] {$b$};
 \ifdim\qy pt>0pt
  \draw[diagramFocus!70!black,very thick] (0,0)--(2.8,\qy);
  \fill (2.8,\qy) circle(1.4pt) node[above] {$q$};
  \node at (2.25,-1.65) {$a\to q$};
 \else
  \draw[diagramFocus!70!black,very thick] (0,0)--(4.35,.38);
  \fill (2.8,\qy) circle(1.4pt) node[below] {$q$};
  \node at (2.25,-1.65) {$q\to b$};
 \fi
 \end{scope}}
\end{tikzpicture}
\caption{The forced segment $ub$ gives $q\to b$ on the left.
On the right the steeper segment $uq$ gives $a\to q$.}
\label{HSS010}
\end{figure}
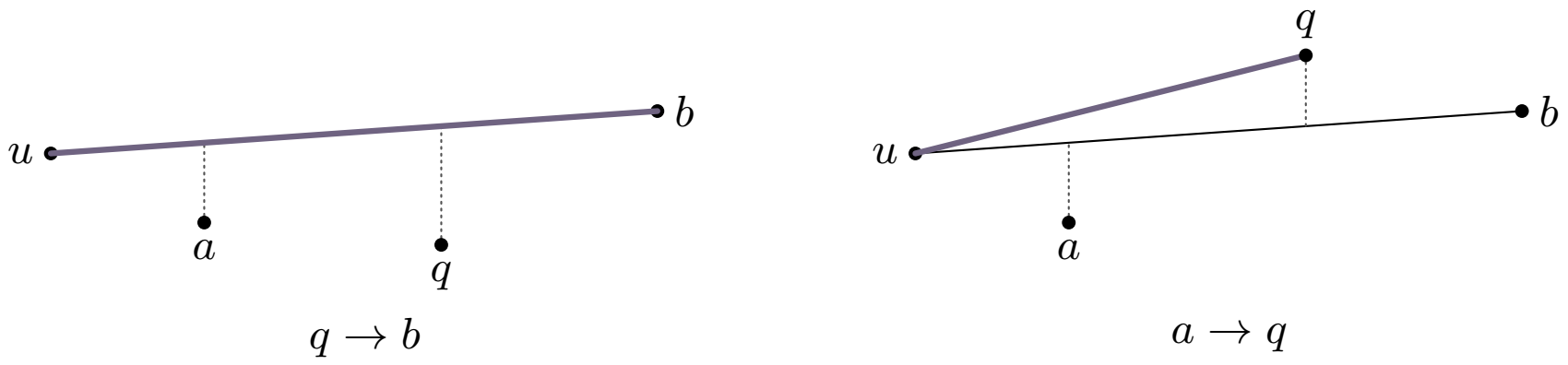

For $p\prec q$ put $\theta=\theta(p,q)$. We have
\[
 y_p(\theta)\leqslant j\quad\Longrightarrow\quad
 q<_{\pi_j}p\quad\Longrightarrow\quad y_q(\theta)<j .
\]
The first implication uses the forced segment $pq$ itself. For the second,
follow a directed path from $p$ to $q$, and let $a\to b$ be its
first arrow ending on or below the line $pq$. Then $a$ lies on or
above $pq$. If $ub$ is a forced segment giving this arrow, then
$u$ also lies on or above $pq$, since $u\preccurlyeq a\prec b$ and
$a$ lies on or below $ub$. It follows that
$\theta(u,b)\leqslant\theta(u,q)\leqslant\theta$. By monotonicity and~\eqref{HSS005},
\[
 y_q(\theta)\leqslant y_q(\theta(u,q))<y_u(\theta(u,q))
                   \leqslant y_u(\theta(u,b))\leqslant j.
\]

As $j$ increases, arrows can only be added. The two implications
show that no pair has reversed at $j=0$, that all have reversed
at $j=U$, and that the exchange row satisfies $y_q<r\leqslant y_p$.
At its secant vertex $p$ has therefore taken its $r$th north
step, whereas $q$ has yet to take it. This gives $k_r(p)\leqslant x_p$
and $x_q\leqslant k_r(q)$.

Finally, reflect $X$ in a horizontal line. This interchanges caps
and cups, so that the reflected ending vertex is $(z_p,A-x_p)$ at
the reflected slope. Take $\sigma_i$ to be the reverse of the
reflected row order at $A-i$. The reflected exchange row $r'$
satisfies $A-x_q<r'\leqslant A-x_p$. Hence $s=A-r'$ satisfies
$x_p\leqslant s<x_q$.
\end{proof}

Fix the sweeps of Lemma~\ref{HSS008} for each $X$ and denote the exchange indices
by $r(p,q)$ and $s(p,q)$ in either order of the pair. We add a
superscript $X$ when necessary. On a single path write $M\leqslant M'$
if the time of $M$ is at most the time of $M'$.

For a vertex $M=(i,j)$ let $X_M$ be the set of all $p\in X$ such
that $P_p^X$ visits $M$. The two secant vertices of an edge in
$X_M$ are both strictly before $M$ or both strictly after $M$,
since otherwise they would be comparable. Call the edge
\emph{before} or \emph{after} $M$ accordingly. By~\eqref{HSS009},
in the first case $r\leqslant j$ and $s<i$, and in the second $r>j$
and $s\geqslant i$. Thus the two orders have a common restriction
\[
                     O_M=\pi_j|X_M=\sigma_i|X_M
\]
which reverses precisely the edges before $M$.

Suppose that $p$ attains $M$ at $\theta$. By monotonicity an edge
$pw$ in $X_M$ is before $M$ precisely when $\theta(p,w)>\theta$.
Equality would put a secant vertex at $M$. For $p\prec w$,
$w<_{O_M}p$ requires that the edge be before $M$, and for
$w\prec p$ it requires that the edge be after $M$. In both cases
we obtain
\begin{equation}\label{HSS011}
            w<_{O_M}p\ \Longleftrightarrow\
            \eta_w-\eta_p>\theta(\xi_w-\xi_p).
\end{equation}

\begin{definition}\label{HSS012}
A \emph{mark} on $\varnothing\ne Z\subseteq X$ is a vertex $M$
such that every $p\in Z$ attains $M$ in $X$ at the slope of an
edge $pq$ with $q\in X\setminus\{p\}$. We say that $pq$
\emph{realizes} the mark at $p$. The point $q$ may depend on $p$.
\end{definition}

By~\eqref{HSS005} a mark is strictly between the endpoints of the
path. Denote by $\theta_p^X(M)$ the largest secant slope of $P$
at which $p$ attains $M$ in $X$. For $p\in Y\subseteq P$, write
$x_p^Y(M)=x_p^Y(\theta_p^X(M))$, and similarly for the other ranks.
Thus the slope is fixed by $X,p,M$ even when $Y$ varies.

We say that a chain is \emph{before} $M$ if all its edges are
before $M$, and similarly for \emph{after}. On a cap in $Z$, the edges before $M$ precede those after $M$.
Indeed an edge after $M$ followed by one before it would give a slope
increase at their common point. A cup splits in the opposite order.
Either part may be empty.
In particular the maximum lengths of caps ending at $p$ before the
mark and starting at $p$ after it are $x_p^Z(M)$ and $w_p^Z(M)$.
For cups ending after the mark and starting before it the maxima are
$z_p^Z(M)$ and $v_p^Z(M)$. Splitting a longest chain, and
conversely joining two chains at $p$, now gives
\begin{equation}\label{HSS013}
 \begin{aligned}
 A(Z)&=\max_{p\in Z}\bigl(x_p^Z(M)+w_p^Z(M)\bigr),\\
 U(Z)&=\max_{p\in Z}\bigl(z_p^Z(M)+v_p^Z(M)\bigr).
 \end{aligned}
\end{equation}

\begin{definition}\label{HSS014}
A \emph{bound} in $X$ has a side, a nonempty set $Z\subseteq X$
called its \emph{carrier}, a mark on $Z$, and two nonnegative
integer entries. It \emph{covers} the points of $Z$. For a
\emph{left bound} with mark $L$ and entries $(\ell_x,\ell_y)$
we require
\[
                  x_p^Z(L)\leqslant\ell_x,\qquad z_p^Z(L)\leqslant\ell_y
                       \qquad(p\in Z).
\]
For a \emph{right bound} with mark $R$ and entries $(r_x,r_y)$
we require
\[
                  w_p^Z(R)\leqslant r_x,\qquad v_p^Z(R)\leqslant r_y
                       \qquad(p\in Z).
\]
The \emph{sum} of a bound is the sum of its two entries.
\end{definition}

Thus a left bound controls caps before its mark and cups after it,
and a right bound controls caps after its mark and cups before it.
These inequalities persist on every nonempty subset of the carrier.
We shall compare them with the numbers of steps selected on a fixed
path at each point.

For each nonempty $Y\subseteq P$ there are two \emph{rank families} $\C$,
one consisting of the ending paths on $Y$ and one of the starting
paths on $Y$. Traverse all these paths and a separate \emph{primary path}
$P_p=P_p^P$ for each $p$ on one common list of positions. Prescribe
positions for their origins, their ranks at all distinct secant slopes
of $P$ in decreasing order, and their endpoints. A shared slope has
one position. Between prescriptions interleave the intervening unit
steps arbitrarily, one path at a time, moving even the two copies of
$P_p^P$ separately. Reserve a stationary position for every prescribed
slope, even if no path has moved. Fix this list once and for all.

\begin{definition}\label{HSS015}
A \emph{selection} $V$ at $p$ is a subset of the step positions of $P_p$.
Use $V$ also for the path of retained steps in order. Its coordinates
$f_1,f_2$ count the selected east and north steps up to each list
position, so its time is $f_1+f_2$. Write $(a,c)$ for its endpoint. We also
write $V_p$ for the selected path at $p$ when the selection is
understood.
At a mark $M$ read every traversal at the prescribed position for
$\theta_p^X(M)$, as in $f_1(M)$. Write $\C_{p,i}$ for coordinate $i$
of the path at $p$ in a family containing $p$. For $b\geqslant0$ we say that the
\emph{comparison} with error $b$ holds if on every interval $(u,v]$
of the common list,
with $\Delta f=f(v)-f(u)$,
\begin{equation}\label{HSS016}
                     \Delta f_i\leqslant\Delta\C_{p,i}+b\qquad(i=1,2).
\end{equation}
\end{definition}

For a bound with carrier $Z$ and a selection $V$ at $p\in Z$,
we make the comparison at $p$ with the ending family on $Z$ for
a left bound and the starting family on $Z$ for a right bound.
Applying~\eqref{HSS016} to the intervals before and after the mark
gives the following inequalities, where we also specify the
constants $\alpha,\beta$ used below.
\begin{equation}\label{HSS017}
\begin{array}{c|cc|cc}
 &\text{cap}&\text{cup}&\alpha&\beta\\ \hline
 L& f_1(L)\leqslant\ell_x+b & c-f_2(L)\leqslant\ell_y+b &1&c\\
 R& a-f_1(R)\leqslant r_x+b & f_2(R)\leqslant r_y+b &-1&a
\end{array}
\end{equation}
Indeed, on the ending path the first coordinate increases by
$x_p^Z(L)$ up to $L$ and the second by $z_p^Z(L)$ from $L$ to
the end. On the starting path the first coordinate increases by
$w_p^Z(R)$ from $R$ to the end and the second by $v_p^Z(R)$ up to $R$.

The \emph{slack} of an inequality is its right side minus its left
side. For a bound of sum $T$, denote by $\Delta$ or $\Delta_p$
the sum of the two slacks in its row of~\eqref{HSS017}. If $w$ is the
selected time at the mark, addition gives
\begin{equation}\label{HSS018}
                 \alpha H_V(w)+\Delta=T-\beta+2b .
\end{equation}
The bound is \emph{$d$-tight} at $(p,V)$ if it covers $p$, the required
comparison holds at $p$ for $V$, and $\Delta_p\leqslant d$.

Call left and right bounds \emph{complementary} when their sums add to
$\chi-2$. Suppose comparison holds for the left one at $p$ and for
the right one at $q$, with selected times $u,w$ at the marks
and a common selected endpoint $(a,c)$. Put $s=a+c-\chi$. Adding \eqref{HSS018} gives
\begin{equation}\label{HSS019}
 H_{V_q}(w)-H_{V_p}(u)=s+2-4b+\Delta_p+\Delta_q .
\end{equation}
In particular, complementary bounds force a difference in height
whenever $s+2>4b$. We now use~\eqref{HSS017} at a single point.
In this case the order of the marks determines which of the two
selected coordinates can be eliminated.

\begin{lemma}\label{HSS020}
Let $L,R$ be the marks of a left and a right bound in $X$.
Suppose that for every $p$ in a nonempty set $Y$ there is a
selection at $p$ making both bounds $d$-tight with the same
$a,c,b$ for all $p$. Then
\[
      R\leqslant L\ \Longrightarrow\ A(Y)\leqslant a+2d,\qquad
      L\leqslant R\ \Longrightarrow\ U(Y)\leqslant c+2d .
\]
\end{lemma}
\begin{proof}
Let $Z$ be the carrier of the left bound. Each of the four
slacks in~\eqref{HSS017} lies between zero and $d$. In particular,
restricting the right bound to $Y$ gives
\[
           w_p^Y(R)\leqslant a-f_1(R)+d,\qquad v_p^Y(R)\leqslant f_2(R)+d.
\]
Suppose $R\leqslant L$. Since the two marks occur in this order on the
common list by monotonicity of the ending rank vertices, comparison on $Z$ between them gives
\[
 f_1(L)-f_1(R)\leqslant x_p^Z(L)-x_p^Z(R)+b.
\]
Consequently
\[
 x_p^Y(R)\leqslant x_p^Z(R)\leqslant\ell_x+b-f_1(L)+f_1(R)\leqslant f_1(R)+d .
\]
Adding the estimate for $w_p^Y(R)$ and using~\eqref{HSS013} yields
$A(Y)\leqslant a+2d$.

If $L\leqslant R$, then $y_p^Z=U(Z)-z_p^Z$ gives
\[
 f_2(R)-f_2(L)\leqslant z_p^Z(L)-z_p^Z(R)+b.
\]
Hence
\[
 z_p^Y(R)\leqslant z_p^Z(R)\leqslant\ell_y+b+f_2(L)-f_2(R)\leqslant c-f_2(R)+d .
\]
Adding the estimate for $v_p^Y(R)$ proves $U(Y)\leqslant c+2d$.
\end{proof}

We can now bound both chain lengths at once. Suppose that at each
point of $Y$ we have a selection with the same endpoint $(a,c)$
and the same three $d$-tight bounds. If their marks occur in the
order $LRL$ or $RLR$, applying Lemma~\ref{HSS020} to the two
consecutive pairs gives $A(Y)\leqslant a+2d$ and $U(Y)\leqslant c+2d$.
We must find such triples while controlling the number of distinct
bounds used among nearby paths.
To state the required estimate we introduce some counting conventions.

A \emph{list} of points is a finite set of labelled occurrences
together with a map assigning a point to each occurrence. We call
the occurrences \emph{copies}. A sublist is a subset of these
occurrences. When there is no danger of confusion, we use $p$ both
for a copy and for its underlying point. A condition on a point
includes all its copies, which are tied in any order of the points
unless we explicitly break ties. For a nonempty list $F$ put
\[
                  \dens_F(T)=\frac{|\{p\in F:T(p)\}|}{|F|}.
\]
Here a set stands for the condition of membership in it, and a
comma between conditions means that both are to hold.

Suppose each copy $\omega$ in a list has a selected path $V(\omega)$
of length $n$ and carries some data $A(\omega)$. For $\lambda\geqslant0$
define the \emph{local count} of the data by
\[
 \N_\lambda(A)=\max_z
        \card{\{A(\omega):\norm{H_{V(\omega)}-z}\leqslant\lambda\}},
\]
where $z$ ranges over real functions on $\{0,\ldots,n\}$. We count
distinct values, taking the count to be zero for an empty list.
More generally, a ball of copies is the inverse image of a ball
under the specified map. If the radius decreases at each stage,
the local counts multiply as upper bounds. Indeed, in a smaller ball
we may first count the old values in the larger ball with the same
centre and then count the new values separately for each old value.

Suppose the first assertion of the~\ref{HSS002} is false.
Let $\Lambda$ tend to infinity through positive integers and put
\[
 N_0=\lfloor\sqrt\Lambda\rfloor,\qquad W_0=\Lambda^{16},\qquad
 \rho_0=2^{W_0},\qquad K_0=\rho_0^{32}.
\]
Put $H=\chi+2$, $L=\lceil\log H\rceil$, $t_0=K_0L$ and $N=|P|$.
Since $(\log N-\chi)/L$ is unbounded, for each $\Lambda$ we can
choose $P$ such that
\begin{equation}\label{HSS021}
                          \log N>\chi+4\Lambda t_0 .
\end{equation}
By~\eqref{HSS006} we have $\log N\leqslant2\chi-2$ and hence
$\chi>4\Lambda t_0$. In particular
$L>32W_0$ and $\chi$ tends to infinity.

For each integer $s\leqslant\chi$ such that $t=s/\Lambda\geqslant t_0$, put
\[
        n=n_t=\chi+s,\qquad b=10t,\qquad \HH=2^{\xi t},
        \qquad \xi=1/\Lambda .
\]
Here $n$ denotes a word length. The \emph{scale} $t$ need not be an
integer. At this scale take one copy $\omega=(p,V)$ for each choice
of $n$ steps of the primary path $P_p$. Its sign word is denoted by
$w_\omega$. Distinct selections are counted separately even when
they give the same word.

All asymptotic estimates along~\eqref{HSS021} are uniform in the
indicated choices. The notation $o(v)$ for $v>0$ denotes a quantity
whose ratio to $v$ tends to zero. Constants in $O(\cdot)$ are
absolute unless specified otherwise. Since $L\leqslant t/K_0$ and
$\log\HH=t/\Lambda$, we have
\[
        H^{O(1)}=\HH^{o(1)},\qquad
        \HH^{O(1)}=2^{o(t)},\qquad N_0t=o(s).
\]

We keep the scale and the selections fixed during the iteration.
A second parameter $W$ will decrease. For $3W_0/4<W\leqslant L$ put
\begin{equation}\label{HSS022}
 \rho=2^W,\quad D=s\rho^{16},\quad D_1=s\rho^{12},\quad
 D_2=s\rho^9,\quad d=\lfloor D_1/10\rfloor .
\end{equation}
Replacing $W$ by $3W/4$ replaces $(D,D_1)$ by $(D_1,D_2)$.
We shall use $D$ to bound the excess and $D_1$ as the radius
in the local count. Put
\[
             \LL=W+s/W^{1/4},\qquad F=2^{\Lambda\LL}.
\]
We have $D\leqslant H^{O(1)}$ and $\log D=O(\LL)$, since $W\leqslant s$ and
$\log s=O(s^{3/4})$. Also
\[
 \Lambda\LL=O(s/K_0+s/\Lambda^3)=o(\log\HH)
\]
by $s\geqslant\Lambda K_0L$, $W>3W_0/4$ and $\log\HH=s/\Lambda^2$.

\begin{definition}\label{HSS023}
An \emph{assignment} on a list $\Omega$ associates with each
$\omega=(p,V)$ a set $X=X(\omega)$ such that $p\in X\subseteq P$.
Different copies of the same point may be assigned different sets.
An \emph{alternating triple} at $\omega$ consists of three bounds
in $X$ covering $p$, with marks in weakly increasing order on
$P_p^X$ and sides $LRL$ or $RLR$. A bound may be used twice.
\end{definition}

\begin{lemma}\label{HSS024}
For all sufficiently large $\Lambda$ in~\eqref{HSS021}, there exist
a scale $t$ and a nonempty list $\Omega_0$ of copies at this
scale, with common selected endpoint $(a,c)$, having the following
property. Let $W$ be as in~\eqref{HSS022} and let
$\varnothing\ne\Omega\subseteq\Omega_0$ have an assignment with
$M=\N_{D_1}(X)$ satisfying
\begin{equation}\label{HSS025}
     E(X)\leqslant D\quad\text{at every copy},\qquad
     M|\Omega_0|/|\Omega|\leqslant\HH^{1/\sqrt\Lambda}.
\end{equation}
Then $W>W_0$. Moreover, at least $|\Omega|/4$ copies can be given
alternating triples of $d$-tight bounds in their assigned sets.
For each fixed $X$, at most $F^2$ distinct bounds are used in any
one $D_2$-ball of selected heights.
\end{lemma}

To see the role of the last assertion, group the copies receiving
triples by their assigned set and their ordered triple. If $X'$ is
the set of underlying points of one group, Lemma~\ref{HSS020} applied
to the two adjacent pairs gives
\[
                 S(X')\leqslant a+c+4d=\chi+s+4d<\chi+D_1.
\]
For each old set there are at most $F^6$ such groups in a
$D_2$-ball. We shall sum these costs in Section~\ref{HSS089}.
We now turn to the proof of Lemma~\ref{HSS024}, beginning
with the construction of the list $\Omega_0$.

\section{Selecting lattice paths}\label{HSS026}

We first select paths for which the comparisons in \eqref{HSS016} can
be made with rank families chosen later in the proof. We also assign a nearby sign sequence to
each of these paths, controlling how often a sequence occurs.

A \emph{request} is a pair $(\omega,\C)$, where $\omega=(p,V)$ is a
copy and $\C$ is a rank family containing $p$. The request is satisfied
if \eqref{HSS016} holds at $p$ for $V$ and $\C$. A ball in the space of
sign sequences meets the request if it contains $w_\omega$. Throughout
this section the centres of balls may be words of arbitrary length.

\Needspace{10\baselineskip}
\begin{lemma}\label{HSS027}
There exist a scale $t$ and a list of $M\geqslant 2^\chi$ copies at this
scale with the following properties, where $\eta=\HH^{-3}$.
\begin{enumerate}
\item\label{HSS028} Suppose that in a system of requests on the list, the requests
met by any one ball of radius $30t$ involve at most $2^{t/2}$ distinct
families. Then at most $\eta M$ copies fail to satisfy some request.
\item\label{HSS029} To all but at most $\eta M$ copies $\omega$ we can assign words
of length $n$ at distance at most $30t$ from $w_\omega$, using each word
at most $M_0=\lfloor M2^{s/3-\chi}\rfloor$ times.
\end{enumerate}
\end{lemma}

To see how a failure of \eqref{HSS016} can be used, suppose that on
an interval the selected path takes many more east steps than the
path in the requested family. We may replace the selected east steps
by those of the second path, putting all the extra east steps together
at the end of the interval. The long run so obtained reduces the number
of possible words. We use the following observation to choose such
intervals simultaneously for the two kinds of steps.

\begin{lemma}\label{HSS030}
Let some subsets of the positions of a two-letter word be marked,
and let one member of each marked subset be distinguished. There is
an unmarked subset $U$ such that for every position outside $U$ there
is a marked subset $V$ distinguishing that position and satisfying
\[
 \bigl||V|-|U|\bigr|\leqslant1,\qquad
 \bigl||V\cap I\cap B|-|U\cap I\cap B|\bigr|\leqslant1
\]
for every interval $I$ of positions and each of the two sets $B$ of
positions occupied by the same letter.
\end{lemma}
\begin{proof}
Place the positions of one letter before those of the other,
preserving their original order within each letter. Give a marked
subset its distinguished position as label, and an unmarked subset
the label $0$.

Fix an arbitrary set of positions which will always be selected.
Arrange the remaining $r$ positions, called free positions, and $0$
on an oriented circle, identifying arrangements differing by a
rotation. In the linear order of free positions induced by the
reordering above, let $h$ be the predecessor of a given $i$, taking
$0$ as predecessor of the first position. Starting at any gap of
the circle, read the symbols clockwise and select precisely those
free positions $i$ for which $h$ is read before $i$. The gap
receives the label of the resulting subset, including the fixed
positions.

Moving the gap past a free position $i$ adds $i$ and removes its
linear successor, if any. Thus the only initial segment of the free
positions whose count changes is the one ending at $i$, and its
count increases by one. Of any two gaps, we can proceed clockwise
from one to the other without passing $0$. Each initial count then
increases by at most one. Taking differences, the two selections
differ in size by at most one on every interval of the reordered
positions. This applies both to the whole word and to each $I\cap B$.

It therefore suffices to find a circle whose gap labels are $0$ and
the $r$ free positions. Indeed, the selection labelled $0$ omits only
free positions. In the following count we sum over all choices of
the fixed set, hence over all values of $r$. Let $a$ count such
circles and $b$ those with the $r$ free labels and one fixed label.

Count the ways to omit a gap so that the remaining labels are the
$r$ free positions, each occurring once. A repeated free label gives
two possible omissions whenever all free labels occur. Hence the count
is congruent to $a+b$ modulo two. If $r>0$ and the two symbols
bordering the omitted gap are not consecutive in the linear order
beginning with $0$, interchange them, keeping the gap between them
omitted. At every other gap this preserves the order of each
predecessor and its successor in the reading. Thus the selections
are unchanged, and these omissions occur in pairs.

In the remaining case with $r>0$, the two symbols are $i$ and
its predecessor $h$. The retained readings all see them in the
same order. One of these readings has label $i$, so $i$ is selected
and the omitted gap runs clockwise from $h$ to $i$. Delete $i$
from the circle and make it a fixed position. The retained selections
are unchanged, since $h$ now replaces $i$ as predecessor of its
successor, if any. We obtain a circle counted by $b$, with $r-1$
free positions and extra label $i$. Conversely, free the extra fixed
label of any such circle, insert it immediately after its linear
predecessor and omit the gap between them. These operations are inverse. Finally, for $r=0$ there
is just one omission. Consequently $a+b\equiv b+1\pmod 2$, as desired.
\end{proof}

\begin{proof}[Proof of Lemma~\ref{HSS027}]
For each scale $t$ we construct a set $D_t$ of words of length $n$
and mark certain copies. Marking a copy here means recording one
family for which the comparison fails. A copy $\omega$ is covered
if it is marked or if every word of length $n$ at distance at most
$30t$ from $w_\omega$ belongs to $D_t$.

Initially $D_t$ is empty and no copies are marked. In one round we
may add at most $2^{\chi-s/4}$ words to $D_t$ and mark uncovered
copies, provided that in each ball of radius $30t$ the new markings
involve at most $2^{t/2}$ families. If $M$ copies are still uncovered,
perform such a round whenever it covers more than $\eta M$ of them.
Each round leaves at most $2^{-\eta}M$ copies uncovered.
Here and below we use $1-u\leqslant 2^{-u}$ for $0\leqslant u\leqslant1$, which follows
from $2^u\leqslant1+u$ and $(1-u)(1+u)\leqslant1$. The bound on $2^u$
holds at the endpoints, hence at successive midpoints by the
arithmetic--geometric mean inequality, and then by continuity.

There are initially at most $N2^{2\chi}\leqslant2^{4\chi}$ copies. Thus
after $O(\chi/\eta)=2^{o(t)}$ rounds the procedure stops, with
\begin{equation}\label{HSS031}
 |D_t|\leqslant 2^{\chi-s/5},\qquad
 \text{at most }2^{t/2+o(t)}\text{ families recorded per ball}.
\end{equation}
At this point no further round covers more than $\eta M$ copies.

Suppose that fewer than $2^\chi$ copies remain uncovered at every
scale. Since there are at most $\chi$ scales, at most $\chi2^\chi$
points have an uncovered copy. We shall show that each remaining
point $p$ admits a short description, using the markings at all
scales.

For each marked selection $V$ at $p$ let $\lambda$ be its scale
and $\C$ its recorded family. Choose a coordinate $\nu$ and a
shortest interval $(u,v]$ of the common list on which
$D=V_\nu-\C_{p,\nu}$ increases by more than $10\lambda$, where
$V_\nu$ counts the selected steps in coordinate $\nu$. The first
and last steps increase $D$, so both are selected primary steps in
this coordinate. By minimality,
\[
 D(v)-D(u)=\lfloor10\lambda\rfloor+1,\qquad
 D(u)\leqslant D(z)\leqslant D(v)\quad(u\leqslant z\leqslant v).
\]
Distinguish the last step. Each selection occurs at most once since
its size determines its scale. Thus Lemma~\ref{HSS030} applies to
the primary steps at $p$, with all selections of other sizes left
unmarked.

Let $U$ be given by that lemma and put
\[
                    t=\max\{t_0,(|U|-\chi)/\Lambda\}.
\]
This is an admissible scale since $|U|\leqslant2\chi$. Each step omitted
by $U$ ends a witnessing interval as above, with
$\bigl|n_\lambda-|U|\bigr|\leqslant1$ and therefore $|\lambda-t|\leqslant1/\Lambda$.
In each coordinate take a witnessing interval ending at the last
omitted step of that kind, and repeat with the last omitted step
not yet covered until there are none left. The intervals chosen in
one coordinate are disjoint, since after choosing $(u,v]$ all
remaining omissions of that kind occur at or before $u$.

We construct a word $w$ on the common list. In each coordinate copy
the primary steps outside its chosen intervals. On each chosen
interval $(u,v]$ use the steps of $\C_{p,\nu}$ instead, appending
at $v$ a run of $\Delta(U_\nu-\C_{p,\nu})$ steps in that coordinate.
Here $U_\nu$ counts the steps of $U$ in coordinate $\nu$.
By Lemma~\ref{HSS030} the length of the run differs from
$\lfloor10\lambda\rfloor+1$ by at most one and hence is at least
$8t$. During a run all other paths pause. Even when intervals for
the two coordinates overlap, the order of the steps is specified,
since only one path moves at a time and the runs occur at distinct
omitted steps.

In each coordinate the resulting path agrees with $U$ outside the
chosen intervals, as each replacement has the required total
increment. At a position $z$ in $(u,v]$, before the run, the
difference between $U_\nu$ and the new coordinate is
\[
       D(z)-D(u)+(U_\nu-V_\nu)(z)-(U_\nu-V_\nu)(u).
\]
The last two terms together have absolute value at most one by
Lemma~\ref{HSS030}, and during the run the difference returns to
zero. Consequently $|w|=|U|$, and the new coordinates differ by
at most $12t$ from those of $U$ and from those of every witnessing
selection, using Lemma~\ref{HSS030} also on initial segments.
By \eqref{HSS004} the corresponding words are within $24t$ of $w$.
If $t>t_0$, then $U$ is an unmarked but covered copy at scale $t$,
so $w\in D_t$.

Suppose that $m$ intervals were chosen. Record $t,m,|w|$ and, for
each coordinate in turn, record the intervals in order by the
primary vertices at their endpoints and the first and last positions
of their runs in $w$. Within each interval before the run record
the constant difference between the new coordinate and the rank
coordinate used there. In each intervening gap, including the end
gaps, record its difference from the primary coordinate. All these
differences are at most $2\chi$ in absolute value. Thus the data
have $H^{O(m+1)}$ possibilities and specify at least $8mt$ signs
of $w$. Finally record $w$ and the family used on each interval.
Once $w$ is known, each family has at most $2^{t/2+o(t)}$ choices
by \eqref{HSS031}, since $24t\leqslant30\lambda$ and at most three scales
satisfy $\bigl|n_\lambda-|w|\bigr|\leqslant1$.

We verify that this determines $p$. Suppose that $p\prec q$ have
the same description. Each recorded primary vertex lies on both
paths. Their primary secant vertices must lie strictly on the same
side of each such vertex, since otherwise they would be comparable.
Hence at the prescribed position for $\theta(p,q)$ both use the same
gap or the same interval in each coordinate. No run takes place there, since every run occurs
at a primary step. Thus in each coordinate both points use the same
family, possibly the primary paths, and the same additive constant.
Every family used at this position contains both points. By
\eqref{HSS005}, even if
different families are used for the two coordinates, the vertex
obtained at $p$ has smaller first coordinate and larger second
coordinate than the one at $q$. This is impossible on the single
path $w$.

Since $L=o(t)$, the number of choices for the data and families
apart from $w$ is at most $H^{O(1)}2^{mt}$. For $t=t_0$ the
prescribed signs leave at most $2^{\chi+\Lambda t_0-8mt}$ choices
for $w$. For $t>t_0$ we have in addition the bound on $|D_t|$ in
\eqref{HSS031}. Thus in the latter case the number of descriptions
for fixed $t,m$ is at most
\[
 H^{O(1)}2^\chi\min\{2^{s-7mt},2^{mt-s/5}\}\leqslant H^{O(1)}2^\chi,
\]
since the second exponent is nonpositive for $mt\leqslant s/5$ and the
first is negative otherwise. Summing over $O(\chi^2)$ pairs $(t,m)$
and restoring the points set aside, we obtain
$N\leqslant H^{O(1)}2^{\chi+\Lambda t_0}$, contrary to \eqref{HSS021}.

Take a scale with $M\geqslant2^\chi$ uncovered copies. For~\textup{\ref{HSS028}}, we may
mark each failing copy with one requested family witnessing its
failure. This is allowed in a single further round. For~\textup{\ref{HSS029}}, assign
words within distance $30t$ successively, never using a word more
than $M_0$ times. There are at most
\[
                  M/M_0\leqslant 2^{1+\chi-s/3}\leqslant2^{\chi-s/4}
\]
words used $M_0$ times. Adding them to $D_t$ covers all copies still
without a word. In either case the stopping rule gives the assertion.
\end{proof}

We next deduce a bound on the variation of the selected paths.
For all but $o(M)$ copies and for every family of $r\leqslant s/L$
disjoint intervals $(u_i,v_i]\subseteq(0,n]$ with integer endpoints
and total length $\ell=\sum_i(v_i-u_i)$, we have
\begin{equation}\label{HSS032}
 \sum_{i=1}^r |H_V(v_i)-H_V(u_i)|\leqslant8\sqrt{s\ell}+2000rt .
\end{equation}
Indeed, fix the intervals with $\ell>0$ and multiply the letters
on each interval by a prescribed sign. A word for which the sum $T$ of
these $\ell$ letters is at least $8\sqrt{s\ell}$ has at least
$h=\lceil\ell/2+4\sqrt{s\ell}\rceil$ positive letters among them.
We may assume $\ell\geqslant64s$, since otherwise $h>\ell$. Put
\[
     a=\left\lceil\tfrac18\sqrt{\ell/s}\right\rceil,\qquad
     k=16sa\leqslant4\sqrt{s\ell},
\]
where $k$ is an integer since $s=\Lambda t$ is integral, and the
inequality follows from $\lceil z\rceil\leqslant2z$ for $z\geqslant1$.
Change any $k$ of the positive letters to negative ones. Each word
gives at least $\binom hk$ words with at most $\lfloor\ell/2\rfloor$
negative letters in the intervals. Each resulting word has at most
$\binom{\lfloor\ell/2\rfloor}k$ preimages. Since
\[
 \frac{\binom hk}{\binom{\lfloor\ell/2\rfloor}k}
 \geqslant (1+8\sqrt{s/\ell})^k
 \geqslant (1+1/a)^{16sa}\geqslant2^{16s},
\]
where the last inequality follows from the binomial theorem, there
are at most $2^{n-16s}$ original words.

For each $r$ there are at most $2^r(2\chi+1)^{2r}\leqslant2^{4s}$ choices
of intervals and signs, including the signs giving the absolute
increments. Applying
Lemma~\ref{HSS027}\textup{\ref{HSS029}} to
the assigned words,
we lose a fraction of at most
\[
             \eta+\chi 2^{4s+n-16s}M_0/M=o(1).
\]
Passing from the assigned word to $w_\omega$ changes each increment
by at most $60t$, which proves \eqref{HSS032}.

\section{Grouping copies in the primary orders}\label{HSS033}

In applying Lemma~\ref{HSS027}, we shall encounter many intervals in
the orders of a sweep. Our aim is to group copies with nearby reference
values so that most of the intervals containing a given copy occupy
only a small fraction of its group. The intervals will vary with the
row. We shall see that it suffices to change the group of each copy
at most twice.

We first note that $v$ intervals, each in one of the orders of a sweep,
give at most
\begin{equation}\label{HSS034}
                      1+2v+\binom{2v}{2}
\end{equation}
distinct patterns of membership. Indeed, each interval is the difference
of two initial segments. Arrange these $2v$ initial segments in sweep
order, breaking ties arbitrarily, and record membership by a sequence
of zeros and ones. Two points cannot give $101$ and $010$ on the same
three positions, since they would exchange twice. Upon adding the $j$th
initial segment, consider the patterns of length $j-1$ admitting both
extensions. Their sets of ones are linearly ordered by inclusion.
Otherwise, on two earlier positions two such patterns would give $10$
and $01$, and we could extend them to obtain the forbidden pair.
Thus at most $j$ patterns split. Summing over $j$ proves
\eqref{HSS034}. In particular, $v$ intersections of two intervals each
give $O((v+1)^2)$ patterns, by considering their $2v$ defining intervals.

Let $X$ be a nonempty finite list of copies of points in a sweep.
We may use any subset of its rows, in their original order. At each
row used, suppose that the points are partitioned into levels on each
of which the two orders agree. An interval of an order consists of
consecutive points, including all their copies. Each index $e$ in a
finite collection specifies a row $r(e)$, the intersection $V_e$ of
an interval in each of its two orders, and a sublist $N_e$ of $V_e$.
For each $x\in X$ let $E(x)$ be a set of indices such that
$x\in V_e\setminus N_e$ whenever $e\in E(x)$. We call such a pair
$(x,e)$ an \emph{incidence} and put $E_B=\bigcup_{x\in B}E(x)$
for $B\subseteq X$.

Let $z$ be a map from $X$ into a metric space and let $R>0$.
We refer to $z(x)$ as the reference of $x$. Let $m$ tend to infinity.
All estimates below are uniform in the remaining data subject to
the following conditions. Each ball of radius $R$ meets at most $m$
levels at any row used, and for every $x\in X$,
\begin{equation}\label{HSS035}
 \left|\left\{e\in\!\!\bigcup_{\mathrm{dist}(z(y),z(x))\leqslant4R} E(y)
                \,\middle|\, x\in V_e\setminus N_e\right\}\right|\leqslant m .
\end{equation}
In particular, $|E(x)|\leqslant m$.

Suppose that $X$ is partitioned into nonempty parts $c$ on each of
which $z$ is constant. We consider the following two cases.
\begin{enumerate}[label=\textup{(\roman*)},ref={(\roman*)}]
\item\label{HSS036} The parts are singletons, $h=1$, every $N_e$ is empty and
there are no rare sets.
\item\label{HSS037} The integer $h$ grows faster than every fixed power of $m$.
A family of sublists, called \emph{rare sets}, includes the set of
all copies of each point and every $N_e$. For each $x\in X$ and
each part $c$, at most $|c|/h^2$ members of $c$ share a rare set
with $x$, including $x$ itself when $x\in c$.
\end{enumerate}
Put $d=m^{16}$, $\epsilon=d^{-5}$ and $K=\lceil\epsilon^{-2}\rceil$.

\Needspace{17\baselineskip}
\begin{lemma}\label{HSS038}
In either case one can designate certain incidences as accepted and
form three partitions $F_1,F_2,F_3$ of $X$ such that each part lies
in a ball of radius $R$ and in case~\textup{\ref{HSS036}} has size at most $K$.
Writing $F_j(x)$ for the part of $F_j$ containing $x$, we have the
following properties.
\begin{enumerate}
\item\label{HSS039} There is a sublist of size $o(|X|)$, empty in
case~\textup{\ref{HSS036}},
outside which the unaccepted incidences in any one ball of radius
$R/15$ involve at most $m^{O(1)}$ distinct indices.
\item\label{HSS040} For all but $o(|X|)$ copies $x$, the rows can be divided into
three consecutive intervals depending on $x$, possibly empty, such
that for $j=1,2,3$,
\[
 \dens_{F_j(x)}(V_e)\leqslant m^{-5}
\]
whenever $(x,e)$ is accepted and $r(e)$ lies in the $j$th interval.
In each $F_j(x)$ every rare set has density at most $1/h$. In
case~\textup{\ref{HSS036}}, if some incidence at $x$ is accepted, every
point has
density at most $m^{-5}$ in each $F_j(x)$.
\end{enumerate}
\end{lemma}
\begin{proof}
We first form groups in which we can control up to eight incidences
at a given copy. A \emph{choice} is a pair $(x,T)$ with
$\varnothing\ne T\subseteq E(x)$ and $|T|\leqslant8$. There are at most
$m^8$ choices at $x$, as we may write the elements of $T$ in a fixed
order and repeat the last one to obtain a sequence of length eight.

Take a group $B$ of $Kh$ distinct copies in a ball of radius $R$,
no two sharing a rare set, with one choice at each copy, subject to
$\dens_B(V_e)\leqslant\epsilon$ for every index used in these choices.
Continue as long as possible, allowing a copy to occur in several
groups but never using the same choice twice. Thus
$\sum_B|B|\leqslant m^8|X|$.

For each ball of radius $R$ we now construct a short list of indices
meeting all unused choices there, with few exceptions. In the ball
take a maximal collection of unused choices at distinct copies, no
two sharing a rare set, with each index used at most $h$ times.

We claim that this collection has fewer than $2Kh$ choices. Otherwise,
take $2Kh$ of them and let $B$ consist of their copies. By
\eqref{HSS035}, each copy of $B$ lies in at most $m$ of the sets
$V_e\setminus N_e$ with $e\in E_B$. Also $|B\cap N_e|\leqslant1$. Hence
\[
 \sum_{e\in E_B}\dens_B(V_e\setminus N_e)\leqslant m,\qquad
 \dens_B(V_e)\leqslant \dens_B(V_e\setminus N_e)+\frac1{2Kh}.
\]
Since $1/(2Kh)<\epsilon/4$, fewer than $4m/\epsilon$ indices in
$E_B$ have $\dens_B(V_e)>\epsilon/2$.
Discarding the choices involving these indices costs at most
$4mh/\epsilon<Kh$ choices. Any $Kh$ remaining choices give a further
group, since on restricting to half of $B$ the densities at most
double. This proves the claim.

In case~\textup{\ref{HSS037}} list the indices used $h$ times in the maximal collection.
There are at most $8(2Kh)/h=16K$ such indices. In case~\textup{\ref{HSS036}} list all
indices at the chosen copies, at most $2Km$ in number. Thus both
lists have size at most $b=2Km$ for large $m$. By maximality every
unused choice in the ball meets this list, except possibly at copies
sharing a rare set with a chosen copy in case~\textup{\ref{HSS037}}. In each part $c$
these exceptions number at most $2Kh|c|/h^2=2K|c|/h$.

To make the exceptional sublist independent of the ball, consider
any family of lists of size at most $b$. Construct a tree with root
$\varnothing$. At a node $D$ test one list disjoint from $D$, if
there is one, and give $D$ one child $D\cup\{e\}$ for each index
$e$ on this list. Test through depth eight, creating no children
there. If a set of at most eight indices meets all tested lists, it
meets the entire family. Indeed, follow children inside this set.
At each test the list must contain an element of the set not yet
used. Thus the procedure ends at a node meeting all lists. This
also shows that every inclusion-minimal set of size $i\leqslant8$ meeting
all lists occurs at depth $i$, so there are at most $b^i$ such sets.

Apply this observation separately in each part $c$ to the lists of
all balls of radius $R$ containing $c$. Outside the exceptions for
the at most $1+b+\cdots+b^8$ tested lists, every unused choice in
$c$ meets all these lists. The exceptional fraction is zero in
case~\textup{\ref{HSS036}} and at most $(1+b+\cdots+b^8)2K/h=o(1)$ in
case~\textup{\ref{HSS037}}.

Put $\lambda=R/15$. For each unused choice $(x,T)$ outside these
exceptions choose $A\subseteq T$ of smallest size $i\geqslant1$ such that
$A$ meets the lists of all balls whose centres are within
$(2i-1)\lambda$ of $z(x)$. Here $A=T$ is admissible, since
$(2|T|-1)\lambda\leqslant R$. Leave one incidence $(x,e)$ with $e\in A$
unaccepted for this choice.

Consider now a ball of radius $\lambda$ about $z$. For fixed $i$,
all the sets $A$ of size $i$ chosen in this ball are minimal sets
meeting the same family of lists, namely those for centres within
$(2i-2)\lambda$ of $z$. They meet these lists by the triangle
inequality. If $i>1$, deleting any element misses a list with centre
within $(2i-3)\lambda$ of $z(x)$, by the choice of $i$, hence within
$(2i-2)\lambda$ of $z$. If $i=1$, the list at $z$ suffices.
Consequently at most $\sum_{i=1}^8 i b^i$ indices are left unaccepted
in this ball outside the exceptions.

Leave all incidences at exceptional copies unaccepted and accept
all incidences still undecided. This proves~\textup{\ref{HSS039}}. In particular,
every nonempty set of at most eight accepted indices at $x$ was used
as a choice at $x$ in some group. We next show how to use this fact
to obtain the three intervals in~\textup{\ref{HSS040}}.

Call $e\in E_B$ \emph{heavy} in $B$ if $\dens_B(V_e)\geqslant1/d$.
There are at most $2md$ such indices, by \eqref{HSS035} and
$|N_e\cap B|\leqslant1$. For a choice $(x,T)$ used in $B$, a \emph{witness}
is a member of $B$ agreeing with $x$ on membership in every heavy
set $V_e$ and belonging to none of the sets $V_e$ with $e\in T$.

At every row of a heavy index we seek a witness on the level of $x$
strictly to its right in both orders. We also seek a witness strictly
to its right in the initial order, which we regard as an additional
row with the same order twice and a single level. At each of these
rows partition $B$ by level and pattern of membership in the heavy
sets. In each class the orders agree. More than $8\epsilon|B|$
members strictly to the right of $x$ suffice, since at most this many
are excluded by $T$. Moreover the copies tied with $x$ all lie in
$V_e$ for any $e\in T$, so there are at most $\epsilon|B|$ of them.
Considering the first failure in a class, we therefore see that
at most $9\epsilon|B|$ members of the class can fail.

There are at most $m$ levels and $O((md)^2)$ patterns by
\eqref{HSS034}. Summing over the $O(md)$ rows and all groups, the
fraction of copies for which any required witness is missing is
\[
             O\bigl(m^8\cdot md\cdot m\cdot(md)^2\epsilon\bigr)=o(1).
\]
We exclude these copies from consideration as $x$ only, leaving
all the groups intact.

Fix a remaining copy $x$ with at least one accepted incidence.
Call an interval of rows \emph{good} if in some group using a
choice at $x$ none of the indices accepted at $x$ in the interval
is heavy. Every single row is good. Indeed, on the level of $x$
the accepted sets at this row are intervals containing $x$, since
the two orders agree there. If there are any, reserve the index of
one extending farthest to the right. In every group whose choice at
$x$ includes this index, no accepted index at this row can be heavy.
Otherwise the witness to the right on this level would lie in the
heavy set, hence in the reserved interval, which it must miss.

Take the longest good initial interval, then the longest good initial
interval of the remaining rows, and so on. Suppose that a fourth
interval is needed. Extend each of the first three by the first row
of the next. We obtain three intervals $I_1,I_2,I_3$ which are not
good, each two neighbours sharing just one row. Reserve one index
as above at each of the two shared rows whenever possible. Consider
only groups whose choices at $x$ contain all the reserved indices.
Any six accepted indices can still be included in one such choice,
since at most two indices were reserved. In each of these groups
each $I_i$ has a heavy accepted index away from the shared rows.

Fix a witness initially to the right of $x$ in each such group.
At each boundary of two neighbouring intervals use the order just
before their shared row. Choose three of the fixed witnesses as
indicated below, allowing repetitions. For each take, in its group,
one heavy accepted index from each of the two indicated intervals.
\[
\begin{array}{c|c}
 \text{witness}&\text{intervals}\\ \hline
 \text{rightmost at the boundary of }I_1,I_2 & I_1,I_2\\
 \text{leftmost at the boundary of }I_2,I_3 & I_2,I_3\\
 \text{rightmost initially} & I_1,I_3
\end{array}
\]
There is a group whose choice at $x$ includes all six indices and
the reservations. Its fixed witness $v$ misses all six sets. Each
of the sets contains both $x$ and the witness $w$ for which its
index was chosen. Since the set is the intersection of two intervals,
if $v$ is to the right of $x$ in both orders of its row, then $w<v$
in at least one of the orders. If $v$ is to the left in both, then
$v<w$ in at least one.

Recall that $v$ starts to the right of $x$ and changes sides at
most once. If it stays to the right throughout $I_2$, the first pair
of indices gives $w<v$ both before and after the first boundary,
where $v\leqslant w$. If $v$ is to the left throughout $I_2$, it stays
there through $I_3$. The second pair gives $v<w$ on either side
of the second boundary, where $w\leqslant v$. In the remaining case $v$
is to the right at the chosen row of $I_1$ and to the left at the
chosen row of $I_3$. The third pair then gives
\[
 v\leqslant w\ \text{initially},\qquad
 w<v\ \text{in }I_1,\qquad v<w\ \text{in }I_3.
\]
In every case two distinct points would exchange twice. This proves
that three good intervals suffice.

Add empty intervals if necessary. For each $j$ and each such $x$
choose a group witnessing goodness of its $j$th interval, using
any of its groups for an empty interval. At exceptions and at copies
without accepted incidences choose the original part $c$. Form $F_j$
by putting copies together if they made the same choice of group
or original part, distinguishing groups even when their underlying
sets coincide.

Each chosen group or part $B$ yields at most one part of $F_j$,
contained in $B$. Declare exceptional the members of those parts
of size less than $|B|/m^9$. This costs at most a fraction
$(m^8+1)/m^9$ per partition. In the other parts densities increase
by at most a factor of $m^9$. Thus an accepted set in the specified
interval has density at most $m^9/d<m^{-5}$. In case~\textup{\ref{HSS037}} the density
of a rare set is at most $m^9\max\{1/(Kh),1/h^2\}\leqslant 1/h$. In
case~\textup{\ref{HSS036}} each point represented in a group has density at most
$\epsilon$ there, since all its copies belong to a set indexed by
a choice at one of them. Hence its density in the resulting part
is at most $m^9\epsilon<m^{-5}$. This proves~\textup{\ref{HSS040}}.
\end{proof}

To construct the list $\Omega_0$ of Lemma~\ref{HSS024}, we
apply Lemma~\ref{HSS038} to intervals of the primary orders
$\sigma_i^P$. The following observation explains why we can use
these same orders for every subset $X$ of $P$.

Let $\iota_r(p)=\iota_r^X(p)$ be the first coordinate of the separate
primary path $P_p$ while it pauses on the common list during the
$r$th north step of $P_p^X$. On any $Z\subseteq X$ on which
$\iota_r=i$ we have
\begin{equation}\label{HSS041}
                  \pi_{r-1}^X|Z=\pi_r^X|Z=\sigma_i^P|Z.
\end{equation}
Indeed, let $p\prec q$ in $Z$ and take ranks at $\theta(p,q)$.
If $r^X(p,q)\leqslant r$, then by \eqref{HSS009} the secant vertex at
$q$ precedes its $r$th north step, so $s^P(p,q)<x_q^P\leqslant i$.
If $r^X(p,q)\geqslant r$, the secant vertex at $p$ follows its $r$th
north step, whence $s^P(p,q)\geqslant x_p^P\geqslant i$. Thus equality with
$r$ is impossible, and the three orders agree on the pair.

Put $h_0=\lceil\log|P|\rceil$. In each primary column
$0\leqslant i\leqslant A(P)$, add dummy entries at the end of $\sigma_i^P$
to obtain length $2^{h_0}$. For each \emph{ordinary index} $j=(i,h)$
of \emph{depth} $0\leqslant h\leqslant h_0$, bisect the padded order successively $h$ times
into equal halves. The nonempty parts left after removing the dummy
entries are called the \emph{cells} of $j$. Write $I_j(p)$ for the
cell containing $p$. The cell at the preceding depth which
contains a given cell is its \emph{parent}. By \eqref{HSS006} there are
at most $(\chi+2)^3$ ordinary indices. Add the index $\varnothing$, with
sole cell $I_\varnothing(p)=P$.

\Needspace{22\baselineskip}
\begin{lemma}\label{HSS042}
There is a nonempty sublist $\Omega_0$ of the list in
Lemma~\ref{HSS027} with the following properties.
\begin{enumerate}
\item\label{HSS043} The primary columns are partitioned into $a_*\leqslant3$ consecutive
pieces, the same for every copy. Place boundaries immediately after
the primary steps entering new pieces and at the two ends of the
common list. The selected vertices at these boundaries are fixed,
in particular the endpoint $(a,c)$. Each copy satisfies
\eqref{HSS032}.
\item\label{HSS044} At each copy some ordinary indices may be excluded. All
other indices are called available. Each index of depth zero and
$\varnothing$ are always available. For each piece $i$ there is
an auxiliary word $W_i$ of length $n$ attached to each copy, with
\[
 d_\infty(W_i,w_\omega)\leqslant1000t,\qquad
 \max_w\dens_{\Omega_0}(W_i=w)\leqslant2^{2s-n}.
\]
The rare sets $T$ of piece $i$ are the copies of any one point and,
for each cell of an ordinary index in this piece, the copies in
that cell which exclude its index. Then
\begin{equation}\label{HSS045}
           \sum_w\max_T\dens_{\Omega_0}(W_i=w,T)\leqslant\HH^{-4}.
\end{equation}
\item\label{HSS046} Suppose that each request is made at an index available at
the requesting copy. For each index $j$ and each of its cells,
consider only requests at $j$ by copies in that cell. Suppose that, among these requests, each ball of radius $1000t$
about a word of length $n$ meets requests involving at most $\HH$
distinct families. Then the fraction of copies failing any request is at
most $\HH^{-2}$.
\end{enumerate}
\end{lemma}
\begin{proof}
Take the copies assigned a word in Lemma~\ref{HSS027} whose selected
paths satisfy \eqref{HSS032}. They number $(1-o(1))M$. Apply
Lemma~\ref{HSS038} in case~\textup{\ref{HSS036}}
with reference $w_\omega$, radius $450t$
in the space of all sign sequences and $m=\HH$. Repeat each order
$\sigma_i^P$ twice and use only the rows between the two occurrences
of each order, giving each such row a single level. At the row for
column $i$ take indices $e=(j,I)$ for all ordinary indices $j$ in
that column and their cells $I$, with $V_e=I$ and $N_e=\varnothing$.
At each copy over $p$ take all incidences with $(j,I_j(p))$. Since
each point belongs to at most $H^3\leqslant m$ cells in all,
\eqref{HSS035} holds.

At copies outside the exceptions in
Lemma~\ref{HSS038}\textup{\ref{HSS040}} exclude
$j$ precisely when the corresponding incidence is accepted. In
particular depth zero remains available, since its unique cell has
density one. Consider any system of requests as in~\textup{\ref{HSS046}} on these
copies. Within each ball of radius $30t$, there are only $\HH^{O(1)}$
available pairs $(j,I)$ by
Lemma~\ref{HSS038}\textup{\ref{HSS039}}. The
words in this
ball lie within $60t$ of any one of them, which has length $n$.
Hence each such pair and also $\varnothing$ contributes at most
$\HH$ families. Since $\HH^{O(1)}=2^{o(t)}\leqslant2^{t/2}$,
Lemma~\ref{HSS027}\textup{\ref{HSS028}}
bounds the total number of failures by $\eta M$.

In particular, at every such copy with no accepted incidence, request
the ending family on the singleton consisting of its point at the
index $(0,h_0)$. Each cell is a singleton, so these requests are
admissible. They all fail, since the singleton path has length zero
and $n>2b$. Thus the list $\U$ of nonexceptional copies with an
accepted incidence still has size $(1-o(1))M$.

The nonempty row intervals of
Lemma~\ref{HSS038}\textup{\ref{HSS040}} give
consecutive
pieces of primary columns. Keep a largest class $\Omega_0$ agreeing
on these pieces, their interval numbers and the selected vertices
at the boundaries. There are $H^{O(1)}$ classes since there are at
most three pieces and all coordinates are at most $2\chi$. Hence
\[
                 M/|\Omega_0|\leqslant H^{O(1)}=\HH^{o(1)} .
\]
This gives~\textup{\ref{HSS043}}, and extending requests by empty lists outside
$\Omega_0$ bounds the failure fraction in~\textup{\ref{HSS046}} by
$\eta M/|\Omega_0|\leqslant\HH^{-2}$.

For each partition $F_l$ give each part the word assigned in
Lemma~\ref{HSS027} to any one of its members. If piece $i$ comes
from interval $l$, let $W_i$ be the word of the part containing
the given copy. Its distance from $w_\omega$ is at most
$2\cdot450t+30t$. Each word $y$ is assigned to at most $M_0$ parts
of this partition, each of size at most $K$. Since
$K=\HH^{O(1)}=2^{o(t)}$, we obtain
\begin{equation}\label{HSS047}
 \dens_{\Omega_0}(W_i=y)\leqslant KM_0/|\Omega_0|
 \leqslant2^{s/3-\chi+o(t)}\leqslant2^{2s-n}.
\end{equation}

Finally, in a part $A$ of $F_l$ meeting $\Omega_0$, every point has
density at most $m^{-5}$. If a copy in $A\cap\Omega_0$ excludes an
index of piece $i$, its cell was accepted in interval $l$. Hence
that entire cell also has density at most $m^{-5}$ in $A$. Thus for
each rare set $T$ of this piece, $|A\cap\Omega_0\cap T|\leqslant m^{-5}|A|$.
Sum over the parts carrying word $y$, maximize over $T$, and then
sum over $y$. The parts are disjoint, so
\[
 \sum_y\max_T\dens_{\Omega_0}(W_i=y,T)
 \leqslant m^{-5}M/|\Omega_0|\leqslant\HH^{-4}.\qedhere
\]
\end{proof}

\section{Exchanges between two lists}\label{HSS048}

We shall apply a sweep to two lists of points. The partitions
provided by Lemma~\ref{HSS038} may differ on the two lists, and
the choice of a partition may depend on the row of the exchange.
The following lemma allows us to fix a part on each side while
retaining a positive fraction of the desired exchanges between them.

Let two nonempty lists of equal size be matched by a bijection.
The lists may coincide. Identify each list with the set $Y$ of
matches. Thus $(y,v)\in Y^2$ specifies the copy at $y$ in the
first list and the copy at $v$ in the second. Take a sweep of
the underlying points from an initial order to its reverse, so
each pair of distinct points exchanges in exactly one row.

Fix a bounded number of partitions of $Y$, each obtained from
one of the lists. A \emph{move} from $y$ consists in choosing
one of these partitions $F$ and passing to any member of the part
$F(y)$ containing $y$, possibly $y$ itself. Divide the rows into
a bounded number of consecutive ranges. A \emph{case} specifies
a range and which list supplies the earlier point in the initial
order. A pair belongs to this case if its points have the specified
order and exchange in that range.

In each case designate one list to receive and the other to send.
Choose a partition $G$ of the senders. At each receiver divide
the range into a fixed number of consecutive intervals, allowing
empty intervals. For interval $j$ use a partition $F_j$ of the
receivers, the same for all receivers in this case. All these
partitions are among those fixed above, and the number of intervals
is bounded. In each case we may declare an $o(1)$ fraction of each
list exceptional.

\Needspace{12\baselineskip}
\begin{lemma}\label{HSS049}
Let $N_0$ tend to infinity through positive integers. Suppose that
for some listed partition $F_*$ of the first list the largest
fraction occupied by any one point in a part is $o(1)$, uniformly
outside parts of total size $o(|Y|)$. Then for some case and some
$j$ there is a product of an $F_j$-part and a $G$-part with the
following properties.
\begin{enumerate}
\item\label{HSS050} Any two matches, one from each part, can be joined by at most
$N_0+1$ moves.
\item\label{HSS051} A fraction bounded away from zero of the product consists of
pairs in the case with neither member exceptional and with exchange
row in interval $j$ at the receiver.
\end{enumerate}
\end{lemma}
\begin{proof}
Suppose otherwise. Passing to a subsequence, we may assume that
the numbers of partitions, ranges and intervals are fixed and
that the largest fraction in~\textup{\ref{HSS051}} among products
satisfying~\textup{\ref{HSS050}}
tends to zero.

We first count walks whose first and last moves use prescribed
partitions. Let $b$ be the number of listed partitions and take
a common multiple $h$ of the integers $b|F(y)|$ for all $F,y$.
For a move from $y$ to $z$ use multiplicities
\[
   \nu_F(y,z)=\frac{h\mathbf1_{\{z\in F(y)\}}}{|F(y)|},
          \qquad \nu=\frac1b\sum_F\nu_F
\]
for a prescribed $F$-move and a free move, respectively. Here
$\mathbf1$ denotes the indicator, equal to one if the indicated
condition holds and to zero otherwise.
Both arrays are symmetric, with all row and column sums equal to $h$.
Thus each move has $h$ choices, and equal multiplicities at all
starting matches give equal multiplicities at all ending matches.

Write $N=N_0$ in this proof. For each $y\in Y$ and $0\leqslant t<N$,
start at $y$ and take an $F$-move, $t$ free moves and a $G$-move.
Use strings of $N+1$ choices, ignoring the last $N-1-t$ entries,
so that each $t$ contributes equally. Of the $\mathcal W=|Y|Nh^{N+1}$
walks let $\mathsf C_{F,G}(B)$ count those with ordered ends in
$B\subseteq Y^2$ and put $c_{F,G}(B)=\mathsf C_{F,G}(B)/\mathcal W$.
Reversal interchanges $F,G$ and reverses the ends. Within any
product of an $F$-part and a $G$-part all pairs occur equally
often, since either end may be changed within its part without
changing the multiplicity of the walk. Every product which occurs
satisfies~\textup{\ref{HSS050}}.

Fix $G$ and omit the first move. For each $y$ the remaining
walks starting at $y$ give a list $L_y$ of $R=Nh^N$ end labels.
Write $L_y(f)$ for the mean of a function $f$ on this list and
$L_y(S)$ for the fraction of entries in $S$. Prepending a free
move replaces the term for $t=0$ by the term for $t=N$. Hence
\begin{equation}\label{HSS052}
    \left|\frac1h\sum_z\nu(y,z)L_z(f)-L_y(f)\right|\leqslant 1/N
                       \qquad(0\leqslant f\leqslant1).
\end{equation}

Order the end labels in any fixed way. Let $P_y$ give the fraction
of $L_y$ in each successive prefix, starting with the empty one.
Averaging over the $|Y|h$ free moves from $y$ to $z$, we claim that
\begin{equation}\label{HSS053}
                 \operatorname{avg}\norm{P_y-P_z}^{3}=\frac{1}{|Y|h}\sum_{y,z}\nu(y,z)\norm{P_y-P_z}^3\leqslant\frac6N.
\end{equation}
For a sequence $P$ write $[P]=a^2+aa'+a'^2$ at a step from $a$ to
$a'$, so $[P]\Delta P=\Delta(P^3)$. The steps correspond to
the end labels, so we may regard $[P]$ as a function on $Y$.
Put $P=P_y$, $Q=P_z$.
The sum of absolute increments of $(P-Q)^3$ is at least twice
its maximum absolute value, since it starts and ends at zero. Hence
\[
\begin{aligned}
  2\norm{P-Q}^3
   &\leqslant\sum [P-Q](\Delta P+\Delta Q)\\
   &=2L_z([P])+2L_y([Q])-4 .
\end{aligned}
\]
Indeed $[P-Q]\geqslant0$ and $|\Delta(P-Q)|\leqslant\Delta P+\Delta Q$.
For the equality use $[P-Q]=2[P]+2[Q]-[P+Q]$ and telescope the
three cubes, whose final values are $1,1,8$. Now $0\leqslant[P]\leqslant3$
and $L_y([P])=\sum[P]\Delta P=1$. Applying \eqref{HSS052} to $[P]/3$
shows that the mean of $L_z([P])$ is at
most $1+3/N$, and the other mean is the same by symmetry. This proves
\eqref{HSS053}. Under any prescribed move the mean cube is at most
$6b/N$ since $\nu_F\leqslant b\nu$. Thus the mean distance is $o(1)$,
being at most $\delta+6b/(N\delta^3)$ for every $\delta>0$.

Use either list for the starts. At each start $y$ take the exchanges
in a fixed case up to a cutoff row of its range, possibly taking none.
Call the relation $B$ a prefix and put $B_y=\{v:(y,v)\in B\}$.
Then $c_{F,G}(B)$ is the mean of $L_z(B_y)$ over the $|Y|h$ prescribed
$F$-moves from $y$ to $z$. We show that
\begin{equation}\label{HSS054}
 c_{F,G}(B)=o(1)\quad\Longrightarrow\quad
              c_{F',G}(B)=o(1)\quad\text{for every listed }F' .
\end{equation}
Reverse all orders if necessary so the start precedes the end until
the exchange. Order the end labels just before the range, breaking
ties consistently. Then $B_y$ is a suffix in this order intersected
with a prefix at its cutoff, since the end must first follow $y$ and
then precede it. Strict comparisons treat copies of a point together.

In label order the members of the symmetric difference
$B_y\triangle B_z$ change sides
at most twice. Before the two suffixes overlap only one side
can occur. In their intersection suppose the cutoff at $y$ comes
first. Every member of $B_y\setminus B_z$ in this intersection
precedes every member of $B_z\setminus B_y$ there at the first cutoff
and follows it at the second. Since any two distinct points exchange
at most once, they must have been in the former order before the
range. Thus in the intersection there is at most one change of side.

Sort each $L_y$ in label order and mark a rank if its entry
belongs to $B_y$. Put $\eta=|Y|^{-1}\sum_y L_y(B_y)$. Averaged
over the $F$-moves from $y$ to $z$, the fraction of ranks marked
in both lists is at least $\eta^2$. Indeed, at a fixed rank and
in a fixed part of $F$ the fraction of ordered pairs marked in
both lists is the square of the marked fraction. Averaging these
squares with the parts weighted by size gives the assertion by
the nonnegativity of the sum of squared deviations.

At a common marked rank either the entry of $L_z$ belongs to $B_y$,
or that of $L_y$ belongs to $B_z$, or the entries straddle one of
the two changes of side. At any cut the fraction of ranks straddling
it is the absolute difference of the two cumulative fractions there.
Thus the last possibility accounts for at most $2\norm{P_y-P_z}$
of the ranks. Taking means and using \eqref{HSS053} and symmetry gives
\[
          \eta^2\leqslant 2c_{F,G}(B)+o(1).
\]
On the other hand \eqref{HSS052} applied to $B_y$ gives
$\sum_{F'} c_{F',G}(B)/b\leqslant\eta+1/N$. This proves \eqref{HSS054}.

Finally, take any case, with the receivers as starts and the prescribed
sending partition $G$ at the end. Let $B_j$ be the prefix through
interval $j$, empty at exceptional starts, with $B_0=\varnothing$.
Our contrary assumption gives
\[
                   c_{F_j,G}(B_j\setminus B_{j-1})=o(1)
\]
since this fraction is an average over products satisfying~\textup{\ref{HSS050}},
and the exceptional ends account for only $o(1)$ of the walks.
By induction $c_{F,G}(B_j)=o(1)$ for every listed $F$. At each
step we first add the new interval with $F=F_j$ and then apply
\eqref{HSS054}.

Restoring the exceptional starts changes the fraction by $o(1)$.
Thus the whole case has fraction $o(1)$ for $F_*,G$. Reverse the
walks and apply \eqref{HSS054} from the other side, taking the
whole range. This gives fraction $o(1)$ for $F_*,F_*$. The boundedly
many cases cover all pairs of distinct points. Pairs of copies
of the same point also account for only $o(1)$ of the walks, by
the hypothesis on $F_*$ on the first list and the equality of
multiplicities on each product of parts. This contradicts the
fact that the fractions sum to one.
\end{proof}

\section{Complementary bounds at an exchange}\label{HSS055}

We now return to Lemma~\ref{HSS024}. We shall associate two
complementary bounds with an exchange of two nearby paths. The
main point is to arrange that many exchanges use the same bound.

Take $\Omega_0$ as in Lemma~\ref{HSS042}. Fix $W$, a nonempty
sublist $\Omega^{\rm init}$ and an assignment as in
Lemma~\ref{HSS024}. By \eqref{HSS025} both $M=\N_{D_1}(X)$
and $|\Omega_0|/|\Omega^{\rm init}|$ are $\HH^{o(1)}$. All
estimates below are uniform in these choices.

We first record how \eqref{HSS045} behaves under restrictions and
partitions. Take the product of $\Omega_0$ with any nonempty
finite set of auxiliary data, identifying each rare set with its
inverse image. For a piece $i$ let a \emph{record} $c_i$ be any
function of $W_i$ and the auxiliary data. Retain a fraction
$\HH^{-o(1)}$ of the product and divide each remaining record
class into at most $\HH^{o(1)}$ parts. The resulting partition
$\F_i$ satisfies
\begin{equation}\label{HSS056}
 \sum_{F\in\F_i}\frac{|F|}{\sum_{F'}|F'|}\max_T\dens_F(T)
                         \leqslant\HH^{-4+o(1)}.
\end{equation}
Here $T$ ranges over the rare sets of piece $i$. Before dividing by
the total size we are summing $\max_T|F\cap T|$ over the parts $F$.
For the partition by $W_i$ and the auxiliary data the normalized
sum is at most $\HH^{-4}$ by \eqref{HSS045}. Merging classes to form
records can only decrease this sum. Restriction increases it by at
most the reciprocal of the retained fraction, and subdivision by at
most the number of parts per class.

At each copy in $\Omega^{\rm init}$ request comparison with the
ending family on its assigned set $X$ at the index $\varnothing$.
This is allowed by \eqref{HSS025} since $1000t\leqslant D_1$. Discard the
copies at which the comparison fails.
Lemma~\ref{HSS042}\textup{\ref{HSS046}} can
be used again for requests depending on the survivors, by making
no requests at the discarded copies.

By \eqref{HSS016} on the entire list, $E(X)\geqslant s-2b>0$. Split the
common list of positions at any one position.
The four coordinate increments of $P_p^X$ on the two sides minus the
corresponding selected increments sum to $E(X)-s$, and each is at least
$-b$. Hence each is at most $E(X)-s+3b\leqslant D$. In particular the times differ by at
most $2D$, and \eqref{HSS004} gives $\norm{H_{P_p^X}-H_V}\leqslant2D$.

Consider copies with the same $X$, possibly $p=q$, and suppose
$|H_{V_p}(u)-H_{V_q}(u)|\leqslant3D$ at a single time $u$. If the vertices
of $P_q^X,P_p^X$ at times $u,v$ differ by at most $h\leqslant10D$ in one
coordinate, then
\begin{equation}\label{HSS057}
 |u-v|\leqslant 2h+8D,\qquad
 |k_r(p)-k_r(q)|\leqslant10D\quad\text{when }u=t_r(q),\ v=t_r(p).
\end{equation}
Indeed time is twice one coordinate plus or minus height. Compare both selected
heights at $u$, then move along $V_p$ to $v$. With $\ell=|u-v|$,
\eqref{HSS032} and the constant extension give
\[
 \ell\leqslant 2h+7D+8\sqrt{s\ell}+2000t .
\]
As $s=o(D)$ the last two terms are $o(D+\ell)$, so first
$\ell=O(D)$ and then $\ell\leqslant2h+8D$. At the two north steps take $h=0$ and use $|t_r(p)-t_r(q)|=|k_r(p)-k_r(q)|$.

We group the remaining copies as follows. A label $J$ records $X$ and the rows of $P_p^X$
at its primary piece boundaries. If $W>W_0$ this is the entire label.
Each row is within $D$ of a fixed selected coordinate, so
\begin{equation}\label{HSS058}
 \#\{J\text{ at fixed }X\}\leqslant (D+2)^{O(1)}=2^{O(\LL)}
                          \qquad(W>W_0).
\end{equation}

For $W\leqslant W_0$ we need some additional information. On the selected
path consider intervals of at most $100D$ steps with absolute height
change greater than $s/2$. Record the last step number of an interval
ending earliest, remove every interval containing that step, and
repeat. The chosen intervals are disjoint since each new one starts
after the preceding recorded step. Moreover, each original interval contains a recorded step.
For the first $j\leqslant s/L$ choices,
\eqref{HSS032} gives
\[
    js/2<8\sqrt{100jsD}+2000jt,\qquad
    j=O(D/s)=O(\rho_0^{16}).
\]
Indeed, $2000t=o(s)$, so squaring gives $j=O(D/s)$.
Since $s/L\geqslant\Lambda K_0$ and $\rho_0^{16}=o(s/L)$, the process must stop
before $\lfloor s/L\rfloor$ choices. For each
recorded step also record the vertex where $P_p^X$ pauses during it.
There are at most $H^{O(\rho_0^{16})}=\HH^{o(1)}$ labels per $X$
in this case, since $\rho_0^{16}L\leqslant t/\sqrt{K_0}=o(\log\HH)$.
Thus in either case \eqref{HSS025} gives $\HH^{o(1)}$ labels in
any $D_1$-ball of selected heights.

A group consists of all remaining copies of one label $J$.
Write $X^0\subseteq X$ for its underlying points and keep both the
label and $X^0$ fixed under later deletions. A piece with boundary rows $j_0,j_1$ now has
the fixed range $j_0<r\leqslant j_1$ of north steps completed in it.
During each such step $\iota_r$ belongs to that piece.

We next show how to join chains across all edges of a suitable
product of sets. Fix $J,r$ and a band $[k,l]$ of integer columns with
$0\leqslant k<l\leqslant A(X)$ and $l-k\leqslant10D$. Allow any specified edges $pq$ in $X^0$ with
\[
       p\prec q,\qquad r(p,q)=r,\qquad k\leqslant k_r(p)<k_r(q)\leqslant l .
\]
At such an edge both secant columns belong to the band by
\eqref{HSS009}. By \eqref{HSS057} at a
single point each secant vertex
is within $30D$ in time, hence also in row, of the end of the
$r$th north step on its path.
Whenever one of these vertices is attained, its selected time $w$
therefore satisfies
\begin{equation}\label{HSS059}
                   |w-(k'+r)|\leqslant 2D+30D+10D\leqslant50D\qquad(k\leqslant k'\leqslant l).
\end{equation}
In particular there are $\poly D$ possible pairs of secant vertices.
Writing $A=A(X)$ and $U=U(X)$ for now, at the slope of an allowed
edge we have
\[
 \begin{array}{ll}
 (x_p,z_p)\leqslant(l-1,U-r), & F_L=l-1+U-r,\\
 (w_q,v_q)\leqslant(A-k-1,r-1), & F_R=A-k-1+r-1 .
 \end{array}
\]
These inequalities follow from \eqref{HSS009} and $w_q\leqslant A-x_q$,
$v_q\leqslant y_q$. Thus $F_L+F_R=\chi-2+\Delta_*$
with $\Delta_*=E(X)+l-k-1\leqslant11D$.

\Needspace{9\baselineskip}
\begin{lemma}\label{HSS060}
Suppose $B\prec C$ are nonempty and every edge between them is allowed.
There are integers $t_L,t_R$ with $t_L+t_R=\chi-2$ and
$F_i-\Delta_*\leqslant t_i\leqslant F_i$ for $i=L,R$
such that on \emph{any} nonempty list in $B$ a left bound of sum $t_L$
covers a fraction at least $1/\poly D$ of the list. The analogous
assertion holds for a right bound of sum $t_R$ on any nonempty list
in $C$. At each covered point the mark is realized by
an allowed edge to the opposite side.
\end{lemma}
\begin{proof}
Colour each edge $pq\in B\times C$ by its ordered pair of secant
vertices. Let $c$ be the number of colours, and put
\[
                       \gamma=\frac{1}{128c^3(\Delta_*+1)}.
\]
By \eqref{HSS059}, $1/\gamma=\poly D$. We first reduce the
assertion to one pair of lists. For a nonempty list on side $i$
take the least integer in $[F_i-\Delta_*,F_i]$ which occurs as the
sum of a bound whose mark is realized at each covered point by
an allowed edge to the opposite side and which covers at least a fraction
$\gamma$ of the list. Take $F_i+1$ if there is no such integer.
These values range over a finite set, so on each side we can choose
a list maximizing this integer. Sums which work for these two lists
work for every list, since increasing an entry of a bound preserves
the bound and its mark.

Form an array with rows and columns indexed by the occurrences
in the two chosen lists. Some colour $(M,N)$ occurs in at least
a fraction $1/c$ of the array. Call this colour red. Order the
rows containing red entries by $O_M$, and the columns containing
red entries by $O_N$, breaking ties arbitrarily and putting unused
rows and columns last. In a row or column call the interval from
the first to the last red entry its \emph{red span}.

An entry lying in both its red spans is red. Indeed, suppose a
nonred entry $pq$ lies between two red entries $pq_1,pq_2$ in its
row. The path of $q$ visits $N$ since its column contains a red
entry. Taking $q_1<_{O_N}q<_{O_N}q_2$ and applying~\eqref{HSS011}
at $q_1,q_2$, we see that $q$ lies below
$pq_1$ and above $pq_2$. Thus $\theta(p,q)$ lies between
$\theta(p,q_1)$ and $\theta(p,q_2)$. By monotonicity $p$ attains
$M$ at $\theta(p,q)$. Applying the same argument in the column
shows that $q$ attains $N$ there, a contradiction. Tied copies
cause no difficulty since they have identical colours at each
opposite entry.

Divide the rows and columns separately into $8c$ consecutive
blocks of sizes differing by at most one, allowing empty blocks.
Keep a red entry if its row span contains its whole column block
and its column span contains its whole row block. In a row of
length $m$ only the two end blocks of the span can cause a loss,
each costing at most $\lceil m/(8c)\rceil-1<m/(8c)$ entries. The
same estimate holds in the columns. Thus at least a fraction
$1/c-2/(4c)=1/(2c)$ of the array remains. Some pair of blocks
contains at least a fraction $1/(128c^3)$ of the entire array in
kept entries. Retain the rows and columns incident with these
entries. Each list retains at least this fraction, and every
intersection of a retained row and column is in both red spans,
hence is red.

\begin{figure}[htbp]
\centering
\begin{tikzpicture}[proof diagram,x=1.08cm,y=.9cm]
\coordinate (p) at (0,0); \coordinate(q) at (9,0);
\coordinate(e) at (3,1.09); \coordinate(f) at (6,1.09);
\coordinate(ee) at (2.7,-1.03); \coordinate(ff) at (6.4,-1.03);
\draw[proof line] (p)--(1.3,.7)--(e) (f)--(7.8,.62)--(q)
(p)--(1.1,-.63)--(ee) (ff)--(7.8,-.65)--(q);
\draw[proof cut] (e)--(f) (ee)--(ff);
\foreach \pt/\lb/\where in {p/p/left,q/q/right,e/e/above,f/f/above,ee/e'/below,ff/f'/below}
 \fill (\pt) circle (1.55pt) node[\where] {$\lb$};
\node at (1.93,.30) {before $M$};
\node at (1.93,-.29) {after $M$};
\node at (7.07,.30) {after $N$};
\node at (7.07,-.29) {before $N$};
\node at (4.5,1.38) {cap};
\node at (4.5,-1.32) {cup};
\end{tikzpicture}
\caption{The dashed edges join two caps and two cups with common
outer endpoints $p,q$. Each joining edge contributes one to the total.}\label{HSS061}
\end{figure}
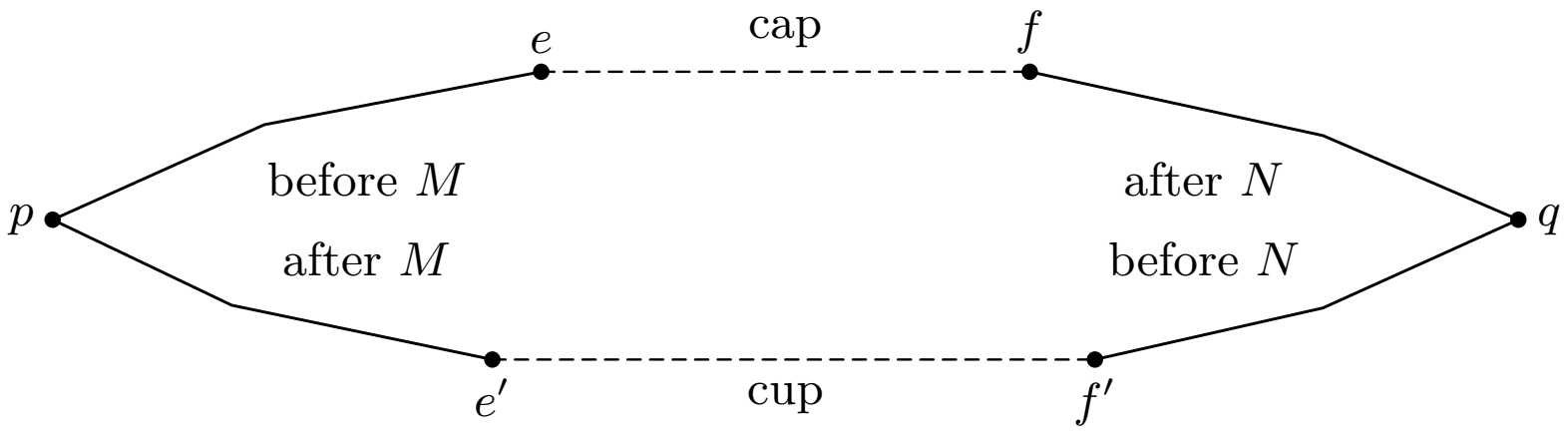

In the retained set on the left, take a longest cap before $M$
and a longest cup after $M$ starting at each $p$, with last points
$e,e'$, respectively. On the right, take a longest cap after $N$
and a longest cup before $N$ ending at each $q$, with first points
$f,f'$, respectively. For \emph{every} choice of $p,q$ we can
join the two caps by $ef$ and the two cups by $e'f'$, as in
Figure~\ref{HSS061}. In fact $ef$ realizes the marks $M,N$ at
$e,f$. Hence the edge entering $e$ has slope greater than
$\theta(e,f)$, and the edge leaving $f$ has smaller slope, whenever
these edges are present. The inequalities for the cup are reversed.

At the joining slopes the cap lengths are at most $x_e,w_f$,
and the cup lengths at most $z_{e'},v_{f'}$, respectively. Let
$a_L,a_R$ be the maximum sums of the two lengths on each side.
Since $p,q$ may be chosen independently and the joined chains
have the same endpoints,
\[
            a_L\leqslant F_L,\qquad a_R\leqslant F_R,\qquad a_L+a_R+2\leqslant\chi.
\]
As $F_L+F_R=\chi-2+\Delta_*$, choose $a_i\leqslant t_i\leqslant F_i$ with
$t_L+t_R=\chi-2$. At each point increase the two lengths within
the two component limits defining $F_i$ until their sum is $t_i$.
The deficits from the two limits have sum $F_i-t_i\leqslant\Delta_*$,
so there are at most $\Delta_*+1$ possible pairs. Keep a largest
class on each side, counting occurrences, and take its underlying
points as the carrier. Every cap before $M$ in the left carrier
starts at some point of that carrier, so its length is bounded by
the first entry chosen at its starting point. Since this entry is
constant on the class, it bounds the ending rank at every point
of the carrier. The same argument applies to cups after $M$.
On the right use the last point of each chain. Thus we obtain the
required bounds and retain at least a fraction $\gamma$ on each side.
\end{proof}

We now choose the products to which Lemma~\ref{HSS060} will
be applied. In particular, we must bound the number of different
comparisons requested at a single cell. Fix a group $J$ and a
row $r$ of one of its pieces. At a copy $p$ let $j_*$ be the
available index of greatest depth in column $\iota_r(p)$ and put
\[
 C_r(p)=X^0\cap I_{j_*}(p)\cap
        \{z:k_r(z)=k_r(p),\ \iota_r(z)=\iota_r(p)\}.
\]
The set $C_r(p)$ consists of points and contains the point of
the copy $p$. The index $j_*$ may depend on the copy. We shall
choose the sums of two complementary bounds using the set
$C_r(q)$ of one endpoint $q$ of an exchange, the sender. Several
senders will be able to use the same bound at the other endpoint
$p$, the receiver.

Write $L,R$ for the earlier and later sides in $\prec$, respectively.
Let $\mu,\nu$ be the sending and receiving sides, $\alpha$ the
sign of $\nu$ in \eqref{HSS017}, and $k=k_r(q)$ the sending level.
Choose orders $<_1,<_2$ on $X^0$ so that $q<_1p$ and $p<_2q$ at an exchange in
the indicated direction, as follows.
\[
 \begin{array}{ccr|cc}
 \mu&\nu&\alpha& <_1&<_2\\ \hline
 L&R&-1&\pi_{r-1}^X&\pi_r^X\\
 R&L& 1&\pi_r^X&\pi_{r-1}^X
 \end{array}
\]
For fixed $\mu,k$ use the band of integer columns $j\in[0,A(X)]$
with $0\leqslant\alpha(k-j)\leqslant10D$, omitting bands of width zero. Write
$B_k$ for the points in $X^0$ with $k_r$ in this band. Allow exchanges
at $r$ in the band with sending level $k$ on side $\mu$. For each
distinct $G=C_r(q)$ at that level put
\[
           Y_G=\{p\in B_k:G<_1p,\ p<_2G\}.
\]
Every point of $G$ exchanges with every point of $Y_G$ at row $r$.
Since no such pair has previously exchanged, $G\prec Y_G$ for
$\mu=L$ and $Y_G\prec G$ for $\mu=R$. Whenever $Y_G\ne\varnothing$,
Lemma~\ref{HSS060} therefore gives sums $S_G,T_G$ on $G,Y_G$,
respectively, with $S_G+T_G=\chi-2$.

Fix a sum $T$ and a level $j\ne k$ in the band. Intersect the
sets $Y_G$ for $T_G=T$ with the level $k_r=j$. By \eqref{HSS009}
the two orders agree on this level, so each nonempty intersection
is an interval of the common order. Partition their union from
left to right. At the first uncovered point choose an interval
containing it that reaches farthest to the right, and take its
uncovered suffix $I$. Repeat until the union is covered. Each of
the original intervals meets at most two suffixes. Indeed, if it
meets a second suffix, it contains the first point of that suffix
and so was available at that step. The chosen interval therefore
covers the rest of it.

For an order $<$ write $\operatorname{span}_{<}I$ for the closed
interval from the first to the last point of $I$ in $X^0$. To each
suffix associate the index and set
\[
 e=(J,\mu,r,k,j,T,I),\qquad
 P_e=\operatorname{span}_{<_1} I\cap\operatorname{span}_{<_2} I .
\]
Although $I$ lies on level $j$, $P_e$ may meet other levels.
For fixed $J,\mu,r,k,j,T$ the $P_e$ are disjoint, since the suffixes
are separated in both orders. If $G_e$ supplied $I$, every $p\in P_e$
satisfies $G_e<_1p,\ p<_2G_e$. Thus $p$ exchanges with $G_e$ in this
row, so \eqref{HSS009} gives
\begin{equation}\label{HSS062}
       \alpha(k-k_r(p))>0,\qquad P_e\cap B_k\subseteq Y_{G_e}.
\end{equation}
For these $J,\mu,r,k$ a copy $q$ at level $k$ \emph{sends to} $e$
if $G=C_r(q)$ has $Y_G\ne\varnothing$, $T_G=T$ and $I\cap Y_G\ne\varnothing$.
The sets
$P_e$ for such indices cover $Y_G$ using at most two per level,
$O(D)$ in all. The point of this construction is that $G_e$ may
differ from $G$ but $T_{G_e}=T_G$. Thus the receiving sum still
complements the sending sum.

For each $G$ with $Y_G\ne\varnothing$ the sending list consists of all copies $q$ in group
$J$ with $C_r(q)=G$. For each $e$ the receiving list consists of the copies
$p$ in this group with point in $B_k$ and $C_r(p)\subseteq P_e$.
Apply Lemma~\ref{HSS060} on each nonempty list, with sum $S_G$
on the first list and $T_{G_e}=T$ on the second by \eqref{HSS062}.
With $\gamma$ as in the proof of that lemma for the corresponding
product, cover at least a fraction $\gamma$ of the remaining entries
at each step until at most a fraction
$2^{-D}$ of the original list remains. This takes at most
$\lceil D/\gamma\rceil=\poly D$ bounds since $1-\gamma\leqslant2^{-\gamma}$.
For each covered entry request \eqref{HSS016} at its $j_*$ on the carrier
of the first bound covering it, in the family specified by its side.
Keep this bound fixed.

For the count in
Lemma~\ref{HSS042}\textup{\ref{HSS046}}, fix
$j_*$ and its cell.
Given $J,r,k_r(p)$ and $\iota_r(p)$, the set $C_r(p)$ is fixed.
This determines the sending set when $p$ sends. When $p$ receives,
at most one $P_e$ for each choice of $\mu,k,j,T$ can contain this
set, by disjointness. Since $D\leqslant H^{O(1)}$, the numerical data
have $H^{O(1)}$ choices and there are $H^{O(1)}$ bounds per list.
Each $1000t$-ball meets only $\HH^{o(1)}$ labels $J$ since
$1000t\leqslant D_1$. Thus each cell uses $\HH^{o(1)}\leqslant\HH$ families in such a ball,
as required. Moreover, each
copy belongs to at most $H^{O(1)}$ lists. Discard all copies left
uncovered on any of their lists and all copies failing any request.
The total loss is at most
\[
        H^{O(1)}2^{-D}|\Omega^{\rm init}|+2\HH^{-2}|\Omega_0|
                                      =o(|\Omega^{\rm init}|).
\]
Here both rounds of comparisons are included. From now on $\Omega$
denotes the surviving list, still a fraction $\HH^{-o(1)}$ of
$\Omega_0$.

We allow repetitions of the surviving copies, each repetition
inheriting all the data fixed so far. For each $e$ let $N_e$
be any sublist of the copies of its label $J$ with point in $P_e$.
An exchange in this group at row $r$ is \emph{in the band} if
$|k_r(p)-k_r(q)|\leqslant10D$. We say that such an exchange is
\emph{successful from $q$ to $p$} if for some index $e$ at this
row in the indicated direction
\[
             q\text{ sends to } e,\qquad C_r(p)\subseteq P_e,\qquad
             p\notin N_e .
\]
Since $p$ lies in the band and $C_r(p)\subseteq P_e$, the sender
and receiver then have fixed bounds of sums $\chi-2-T,T$,
respectively, with the required comparisons.

We note how the marks are situated with respect to a common vertex.
If both paths pass through
$M=(x^*,y^*)$, the receiving mark is strictly before $M$ for $r\leqslant y^*$
and strictly after it otherwise. Indeed $k\leqslant x^*$ in the first case,
$k\geqslant x^*$ in the second. The realizing edge may use another sender but
still has level $k$. By \eqref{HSS009}, a left receiving mark has
column $<k$ and row
$\geqslant r$, whereas a right receiving mark has column $>k$ and row
$<r$. For $r\leqslant y^*$ the left mark therefore has column $<x^*$
and the right mark has row $<y^*$. For $r>y^*$ the left mark has
row $>y^*$ and the right mark has column $>x^*$. If all paths on
$X^0$ pass through $M$, both marks have the asserted position,
since the paths of both endpoints of each realizing edge visit $M$.

\begin{lemma}\label{HSS063}
Fix a piece $i$ and two nonempty lists in one group. Suppose
every rare set of this piece and every $N_e$ in it occupies at
most a fraction $\epsilon$ of each list. Fix which list supplies
the earlier point in $\prec$. Among all pairs in the product,
the fraction exchanging in this order in piece $i$ within the band
and failing in at least one direction is at most $24H^4\epsilon$.
\end{lemma}
\begin{proof}
Fix a row $r$ of piece $i$ and let $I$ be the intersection of
an interval in each of its two orders. We first cover the copies
$p\in I$ with $C_r(p)\not\subseteq I$ by at most $4H^2$ rare
sets. On a level $\iota_r=i'$ the trace of $I$ is an interval
in the restricted primary order by \eqref{HSS041}. Take the
cell through $p$ of least depth contained in the span of this
trace in $\sigma_{i'}^P$. Such a cell exists since the cells
at depth $h_0$ are singletons. Its index must be excluded.
Otherwise the cell used for $C_r(p)$ would be contained in it,
giving $C_r(p)\subseteq I$. At any given depth there are at most two
cells obtained in this way as $p$ varies on the level. Indeed, at positive depth their parents cross an
endpoint of the span and have at most one child inside. There
are at most $H$ columns and $h_0+1\leqslant2H$ depths. This proves the
covering assertion, so the fraction of these copies in either
list is at most $4H^2\epsilon$.

Now fix the receiver $p$ and apply this estimate on the sending
list to $I=\{z:z<_1p,\ p<_2z\}$. Except for the indicated loss,
a sender $q$ exchanging with $p$ in the band has $C_r(q)\subseteq I$,
and hence $p\in Y_{C_r(q)}$. Fixing $q$ instead, apply the same
estimate on the receiving list to each of the at most $2H$ sets
$P_e$ covering $Y_{C_r(q)}$, allowing also for $N_e$. Summing
over at most $H$ rows and both directions, we obtain the bound
\[
              2H\bigl(4H^2+2H(4H^2+1)\bigr)\epsilon
                     \leqslant24H^4\epsilon .\qedhere
\]
\end{proof}

Lemma~\ref{HSS049} gives a product in which a positive proportion
of the pairs exchange in the same interval at the receiver.
To estimate the number of failures by Lemma~\ref{HSS063}, we first
show that these exchanges lie in the band. We use this argument
twice, first to prove that $W>W_0$ and then in
Section~\ref{HSS078} with different partitions.

Take two matched lists in one group $J$, splitting the rows of
each piece into at most two ranges. In each piece $i$ give each
list an original partition $\F_i$. As references use real functions
on $\{0,\ldots,n\}$, extended constantly beyond $n$. Let $Z_i$ be
constant on each part of $\F_i$, and let each member $p$ have one
reference $Z_p^\circ$ common to all pieces. Suppose that for all
matched $p,q$ we have
\begin{equation}\label{HSS064}
 \norm{Z_p^\circ-H_{V_p}}\leqslant D,\qquad
 \norm{Z_p^\circ-Z_i(p)}\leqslant R/2,\qquad
 \norm{Z_p^\circ-Z_q^\circ}\leqslant R .
\end{equation}
Here the first two inequalities apply to both lists. Assume that
$10(N_0+1)R\leqslant D$ and that each part of any additional partition
for piece $i$ lies in a $Z_i$-ball of radius $R$. Within such a
part the references $Z^\circ$ differ by at most $3R$. Hence each
move changes the reference by at most $5R$ even on the other list,
by passing to the partners and back. Allowing also a final passage
to the other list, we see that every pair in the product given by
Lemma~\ref{HSS049} satisfies
\begin{equation}\label{HSS065}
                \norm{Z_p^\circ-Z_q^\circ}\leqslant10(N_0+1)R.
\end{equation}
The selected heights differ by at most $3D$, so all exchanges in this
product lie in the band by \eqref{HSS057}.

Include the sets $N_e$ of each piece among its rare sets, and call
an original part \emph{good} if every rare set occupies at most a
fraction $\delta=\HH^{-1}$ of it. In each application only an
$o(1)$ fraction of the members will belong to bad parts. Since
the copies of any one point form a rare set, any original partition
of the first list can serve as $F_*$. Use $G=\F_i$ for the senders.
Suppose that at nonexceptional members the sending parts are good
and each rare set occupies at most a fraction $\delta^{1/4}$ of
the receiving part. The product in Lemma~\ref{HSS049} contains a
nonexceptional pair in the specified interval, so its two parts
satisfy these conditions. Lemma~\ref{HSS063} therefore excludes at
most a fraction $24H^4\delta^{1/4}=o(1)$ of the product. A fraction
bounded away from zero still satisfies
Lemma~\ref{HSS049}\textup{\ref{HSS051}} and
succeeds in both directions.

We can now prove that $W>W_0$. Suppose $W\leqslant W_0$, so that the
label $J$ contains the extra data concerning changes in height.
Take $N_e=\varnothing$ and let $\F_i$ be the partition by $(W_i,J)$.
There are $\HH^{o(1)}$ labels $J$ per $W_i$, since its copies lie
in one $1000t$-ball. By \eqref{HSS056} the fraction in bad
parts is at most $\HH^{-4+o(1)}/\delta=o(1)$. Since there are at
most three pieces, averaging the sum of these fractions over the
groups gives one group with this property for every piece. Match it to itself by the identity, designating the left point
to receive, and take
\[
             Z_i=H_{W_i},\qquad Z_p^\circ=H_{V_p},\qquad R=2000t .
\]
Here \eqref{HSS064} holds and $10(N_0+1)R=o(s)$.
Use one range and one interval per piece, taking $\F_i$ at both ends and declaring
members of bad parts exceptional. Lemma~\ref{HSS049} and the preceding estimate give a
successful exchange $p\prec q$ with selected heights within $o(s)$.
Let $u,w$ be the selected times of complementary left and right marks at
$p,q$. Both marks lie on the same strict side of each recorded $M$ by
the common vertex observation. At each recorded step $j$ both times are therefore $<j$ or
both are $\geqslant j$, since the rank paths pause at $M$ during this step.
Thus the steps numbered $\min\{u,w\}+1,\ldots,\max\{u,w\}$ include
no recorded step. This interval has
length at most $100D$ by \eqref{HSS059}, so the rule defining
$J$ and \eqref{HSS019} give
\[
\begin{aligned}
 s+2-4b&\leqslant H_{V_q}(w)-H_{V_p}(u)\\
 &\leqslant |H_{V_q}(w)-H_{V_q}(u)|+\norm{H_{V_q}-H_{V_p}}\\
 &\leqslant s/2+o(s),
\end{aligned}
\]
which is impossible since $b=o(s)$. Thus $W>W_0$, proving the first conclusion of
Lemma~\ref{HSS024}. In particular \eqref{HSS058} applies from now on.

We return to all groups. To compare the heights in \eqref{HSS019}
at the same time, fix an index $e$ with sending level $k$ and row
$r$. Put $u=k+r\leqslant S(X)\leqslant n+D$. With the receiver's $\alpha,\beta$
from \eqref{HSS017} we associate with $e$ the \emph{test}
\begin{equation}\label{HSS066}
               \alpha H_{V_p}(u)\leqslant\tau_e,\qquad \tau_e=T-\beta+D_2 .
\end{equation}
For every surviving sender $q$ to $e$ and every surviving member $p$ of its receiving list,
respectively, we have
\begin{equation}\label{HSS067}
        \tau_e-\alpha H_{V_q}(u)\leqslant2D_2,\qquad
        0\leqslant\Delta_p\leqslant\tau_e-\alpha H_{V_p}(u).
\end{equation}
Indeed, for either of these copies, \eqref{HSS059} puts the
selected time of the mark within $50D$ of $u$. The change of
height together with the error $2b$ is therefore at most
$2020t+8\sqrt{50sD}=o(D_2)$ by \eqref{HSS032}
and $\sqrt{sD}=D_2/\rho$.
The sender has sign $-\alpha$ and offset $a+c-\beta$. Since
\[
             \chi-2-T-(a+c-\beta)=-(T-\beta)-s-2,
\]
applying \eqref{HSS018} at the two marks gives
\[
 \alpha H_{V_q}(u)\geqslant T-\beta+s+2-D_2,\qquad
 \alpha H_{V_p}(u)+\Delta_p\leqslant T-\beta+D_2.
\]
This proves \eqref{HSS067}. In particular, a test close to
equality at a receiver gives a bound with small slack there.
In the next section we count how often this can happen.

\section{Counting the possible marks}\label{HSS068}

The time $u$ in~\eqref{HSS066} depends on the exchange. We shall divide
the possible times into groups. For most members of an enlarged
list of copies, only $O(s)$ groups will need to be considered.
A stronger estimate will hold for
the groups in which some test is close to equality. The idea is to
vary the height by the same amount throughout a group. Then all tests
of one sign give upper bounds on a single variable, and only the least
of these bounds matters.

Let $A$ be the largest power of two at most $D_1/100$, and put
\[
 g=\lfloor\sqrt W\rfloor,\quad B_0=2^g,\quad Q=A^7,\quad
 \G=\{l/B_0:l\in\Z,\ |l|\leqslant B_0\}.
\]
Since $B_0\leqslant\rho$ and $A>s\rho^{12}/200$, we have $2B_0\mid A$,
$D=o(Q)$ and
\[
 \frac{(N_0+1)B_0D_2}{A}\leqslant\frac{200(N_0+1)}{\rho^2}=o(1).
\]
The last estimate allows us to compare the heights of different
copies even on the scale $A/B_0$.

For $j\geqslant0$ the \emph{time group} $j$ consists of the integers
$jQ\leqslant u<(j+1)Q$. Put $h_*=\lfloor n/Q\rfloor$ and
$\K=\{j\in\Z:1\leqslant j<h_*\}$. To each vector $x\in\G^\K$ associate
the piecewise linear function $\Psi_x$ with values $Ax_j$ at the
knots $jQ$, where $x_j=0$ for $j\notin\K$. Thus
\[
 \Psi_x((j+\zeta)Q)=A\big((1-\zeta)x_j+\zeta x_{j+1}\big)
 \qquad(0\leqslant\zeta\leqslant1).
\]
When comparing with heights we use only integer times.
We call group $j$ \emph{interior} if $j,j+1\in\K$. Varying both
$x_j$ and $x_{j+1}$ by the same amount translates the graph of
$\Psi_x$ vertically on this interval.

To carry out this variation on sign sequences, divide the steps
$jQ+1,\ldots,(j+1)Q$ for each $0\leqslant j<h_*$ into $A/(2B_0)$
blocks of $M_*=2B_0A^6$ consecutive steps. Let $\mathcal P$ consist
of all choices $\varpi$ of a linear order of the positions in each
block. Form the enlarged list
\[
                   \OO=\Omega\times\G^\K\times\mathcal P .
\]
An empty product has one element. We use $p$ also for a member
$(\omega,x,\varpi)$ of $\OO$ and write $x(p)=x$. The same $x$ and
$\varpi$ are used for every piece.

Fix a piece $i$. In each block of $W_i$ list the positive positions
first and the negative positions second, preserving the order
$\varpi$ within each sign. If the block lies in interval $j$ and
has $k$ positive positions, put
\[
                        z=k-B_0(x_{j+1}-x_j).
\]
The \emph{record} $c_i$ consists of the ordered lists of positions,
the integers $z$ and the unchanged part of $W_i$ after time $h_*Q$.
We store the integers $z$ in each interval by recording the first
one and the differences of all others from it. These differences
are precisely the corresponding differences of the $k$'s. Given
$x$ we can recover $k$ in every block, hence the whole word.

Reading the first $z$ positions in each list as positive and the
others as negative, and returning the signs to their original
positions, gives a second word with the same tail. Denote its
height function by $Z_i$. To see that all these splits are possible,
observe that~\eqref{HSS032} and $d_\infty(W_i,w_\omega)\leqslant1000t$
give
\[
      |2k-M_*|\leqslant8\sqrt{sM_*}+4000t,\qquad
      |z-M_*/2|\leqslant M_*/A^2 .
\]
For the second inequality use $|k-z|\leqslant2B_0$, $s\leqslant A$ and
$\sqrt{sM_*}+t+B_0=o(M_*/A^2)$. On this block the increment of
$H_{W_i}-Z_i$ is
\[
               2(k-z)=2B_0(x_{j+1}-x_j),
\]
which is also the increment of $\Psi_x$. The two functions therefore
agree at every block endpoint, and both vanish after time $h_*Q$.
Within a block the two sets of positive positions are nested, so
$H_{W_i}-Z_i$ is monotone. Its variation is at most $4B_0$. Thus
\begin{equation}\label{HSS069}
 Z_p^\circ=H_{V_p}-\Psi_{x(p)},\qquad
 \norm{Z_p^\circ-Z_i(p)}\leqslant1000t+4B_0\leqslant D_2 .
\end{equation}

We shall count the members of a record class by allowing all sign
sequences of length $n$ in place of $W_i$. Write
\[
          \mathcal D=\{-1,1\}^n\times\G^\K\times\mathcal P .
\]
Consider the class $\mathcal C$ in $\mathcal D$ of a record
occurring in $\OO$. For every $x$ the recovered numbers
$k=z+B_0(x_{j+1}-x_j)$ satisfy $|k-M_*/2|\leqslant2M_*/A^2$.
The record and $x$ determine the word, and in each block any
interleaving of the positive and negative lists recovers an
admissible order. Hence the number of triples in $\mathcal C$
with this $x$ is
\[
                      \prod_{\text{blocks}}\binom{M_*}{k}.
\]
Changing one coordinate of $x$ affects at most $A/B_0$ blocks
and changes each $k$ by at most $2B_0$. In the indicated range
both $(M_*-k)/(k+1)$ and its reciprocal are at most $1+C'/A^2$
for some absolute $C'$. Consequently changing any two coordinates
in succession alters the product by a factor of at most
\[
             (1+C'/A^2)^{4A}\leqslant\sum_{l=0}^{4A}(4C'/A)^l<2 .
\]
In particular, if all other coordinates are fixed, a subset of
$\G^2$ occupying a fraction $\gamma$ of the grid accounts for
between $\gamma/2$ and $2\gamma$ of the triples in this class
with the prescribed coordinates.

We now specify the tests to be used at each member of $\OO$.
For an index $e$ of piece $i$ with time $u=k+r$ we say that a
reference $Z$ \emph{matches} $e$ if
\begin{equation}\label{HSS070}
                     |\tau_e-\alpha Z(u)|\leqslant6A/5 .
\end{equation}
Call $p$ \emph{eligible} for $e$ if its label is the prescribed $J$
and its point belongs to $P_e$. For every index $e$ of piece $i$,
let $N_e$ consist of the eligible members in those $c_i$-classes
of $\OO$ in which their fraction is at most $\HH^{-2}$.
We retain all indices in the definition of a successful exchange.
In forming the lists of tests we consider only indices $e$ having
some sender $q$ in $\OO$ for which $Z_i(q)$ matches $e$.

We need a collection of indices in group $j$ that remains fixed when
$x_j,x_{j+1}$ vary. For interior $j$ form a \emph{coarse record}
$\widehat c_i^{\,j}$ by erasing the first-block integers in
intervals $j-1,j,j+1$ and retaining all the differences.
For noninterior $j$ keep the entire record. At fixed $\omega,\varpi$
the coarse record is unchanged by varying the two knots of an
interior group, since all splits in an interval change by the same
amount. Each coarse class in $\OO$ contains at most $(M_*+1)^3$
full record classes.

For an index $e$ under consideration with $u$ in group $j$, call
$e$ a \emph{candidate} in a coarse class if the fraction of eligible
members exceeds $\HH^{-2}$ in at least one of its full classes.
At each $p$ list, in a fixed order, the candidates for which $p$
is eligible and $Z_i(p)$ matches $e$. In particular, a member of
$N_e$ may list $e$ if another full class supplies the required
fraction.

Suppose $p$ lists $e$ and let $q$ be a matching sender. By
\eqref{HSS069} and~\eqref{HSS070}, both selected heights at $u$
are within $6A/5+A+D_2$ of $\alpha\tau_e$. Hence they differ by
less than $3D$. Since $u=t_r(q)$, it follows from~\eqref{HSS057}
and~\eqref{HSS062} that $p\in B_k$. If $C_r(p)\subseteq P_e$,
then $p$ belongs to the receiving list, so~\eqref{HSS067} gives
\begin{equation}\label{HSS071}
     0\leqslant\Delta_p\leqslant\tau_e-\alpha H_{V_p}(u)
                          \leqslant6A/5+A+D_2<d .
\end{equation}

We bound the fraction of members at which this containment fails
for any listed index. Fix the numerical data $(\mu,r,k,j',T)$,
where $j'$ is the level used to define $I$. These data determine
the time group. The eligible sets are pairwise disjoint, even as
$J$ varies, so at most $\HH^2$ indices have eligible fraction
greater than $\HH^{-2}$ in any full class. Thus at most
$(M_*+1)^3\HH^2$ are candidates in any coarse class. Summing over
the numerical data, at most $H^{O(1)}\HH^2$ indices can be listed
in one full record class. For each index, the proof of
Lemma~\ref{HSS063} covers the failures of $C_r(p)\subseteq P_e$
by at most $4H^2$ rare sets arising from excluded cells.
By~\eqref{HSS056} the fraction of members at which some
containment fails, summed over the at most three pieces, is at most
\[
                       H^{O(1)}\HH^2\HH^{-4+o(1)}<H^{-8}.
\]
We call these members \emph{exceptional}.

For later use, fix a record of one piece. A nonempty list for this
piece determines $J$ by any one of its entries, giving at most
$H^{O(1)}\HH^2$ possibilities. Once $J$ is fixed, membership of
the point in the two intervals defining each candidate set $P_e$
determines the entire list. These intervals belong to the orders
of a single sweep. By~\eqref{HSS034}, at most $2^{O(s)}$ different
lists occur for the record, including the empty list.

At a nonexceptional member $p$, consider all pieces together.
A time group is \emph{occupied} if it contains a listed test.
Define its charge $\omega_j(p)$ to be zero if it is unoccupied,
$g$ if some listed test in it has slack
$\tau_e-\alpha H_{V_p}(u)\leqslant A/B_0$, and one otherwise.

\Needspace{7\baselineskip}
\begin{lemma}\label{HSS072}
There is an absolute constant $C$ such that at least $9|\OO|/10$
members $p$ are nonexceptional, all their listed bounds are
$d$-tight and
\begin{equation}\label{HSS073}
                         \sum_j\omega_j(p)\leqslant Cs .
\end{equation}
\end{lemma}
\begin{proof}
The tightness follows from~\eqref{HSS071}. Since $D<Q$, at most
four noninterior groups meet $[0,n+D]$, and their total charge
is at most $4g$. Fix a piece $i$, a sign $\alpha$ and a parity of
$j$. Consider only the corresponding tests in interior groups.
The pairs of knots used by different such groups are disjoint.

At a nonexceptional member let $m$ be the number of groups occupied
by these tests. Let $h$ count the occupied groups for which
\[
                   \alpha x_j,\ \alpha x_{j+1}\geqslant1/2,
\]
and let $f$ count those containing some test with
$\tau_e-\alpha Z_i(u)\leqslant A/4$. Call the displayed region the
\emph{corner} of group $j$. If a pair of knots lies in this
corner, then $\alpha\Psi_x(u)\geqslant A/2$ throughout the group.
By~\eqref{HSS069} and~\eqref{HSS071} no group counted by $f$
can therefore be counted by $h$.

We first compare the sums of $h$ and $f$ over the nonexceptional
members. In each group counted by $h$ choose one of its tests.
It satisfies
\[
      0\leqslant\tau_e-\alpha H_{V_p}(u)\leqslant6A/5-A/2+D_2=7A/10+D_2 .
\]
Keeping $\omega,\varpi$ fixed, apply the reflection shown on the
left in Figure~\ref{HSS076}, namely
\begin{equation}\label{HSS074}
                  (x_j,x_{j+1})\longmapsto(-x_j,-x_{j+1}).
\end{equation}
The selected height, eligibility and coarse record are unchanged.
Hence $e$ remains a candidate. In the opposite corner we have
$-A\leqslant\alpha\Psi_x(u)\leqslant-A/2$, so by~\eqref{HSS069} the new
reference satisfies
\[
 -6A/5\leqslant-A-D_2\leqslant\tau_e-\alpha Z_i(u)
                         \leqslant A/5+2D_2\leqslant A/4 .
\]
Thus $e$ is still listed and the group contributes to $f$ unless
the image is exceptional. Reflection is an involution for each $j$,
and an exceptional image accounts for at most $n$ groups. Therefore
\begin{equation}\label{HSS075}
                        \sum h\leqslant\sum f+nH^{-8}|\OO| .
\end{equation}

We next keep the full record fixed and vary the word. Fix one list
occurring for this record and impose its tests of the chosen piece,
sign and parity on all triples in the class $\mathcal C$ in
$\mathcal D$. Thus $m,f$ are fixed and $h$ depends on $x$. We say
that a triple \emph{passes} if each of these tests satisfies
\[
             \alpha\big(Z_i(u)+\Psi_x(u)\big)\leqslant\tau_e+D_2 .
\]
Each nonexceptional member with the given list yields a passing
triple $(W_i,x,\varpi)$ by~\eqref{HSS069}. The new slack exceeds
the original one by at most $2D_2$. In this count write $r$ for
the number of groups with some new slack at most $A/B_0+2D_2$.
These include every group
charged $g$ on account of the tests under consideration.

Fix all coordinates except the two of one occupied group.
In this part of $\mathcal C$, the corner accounts for at least
$\frac12(1/4)^2=1/32$ of the triples. For a group counted by $f$,
the corner is forbidden to passing triples since $A/4+D_2<A/2$.
On the other hand, at most a fraction $4/B_0$ satisfy all the
tests of this group and contribute to $r$. Indeed, on the diagonal
$x_{j+1}-x_j=v$ we have
\[
                 \Psi_x((j+\zeta)Q)=A(x_j+\zeta v).
\]
Every test gives an upper bound on $\alpha x_j$. If all hold and
one has slack at most $A/B_0+2D_2$, then the least of these bounds
exceeds $\alpha x_j$ by at most $1/B_0+2D_2/A<2/B_0$. Hence at most two
grid points qualify on each of $4B_0+1$ diagonals. Allowing the
factor two for multiplicities gives the bound
\[
                   \frac{4(4B_0+1)}{(2B_0+1)^2}<\frac4{B_0}.
\]

\begin{figure}[htbp]
\centering
\begin{tikzpicture}[proof diagram,x=12mm,y=12mm]
\begin{scope}
 \fill[diagramFocus] (.5,.5) rectangle (1,1);
 \fill[diagramRegion] (-1,-1) rectangle (-.5,-.5);
 \draw[proof cut] (-1,-1) rectangle (-.5,-.5);
 \draw[proof axis] (-1.12,0)--(1.14,0) node[right] {$x_j$};
 \draw[proof axis] (0,-1.12)--(0,1.16) node[above] {$x_{j+1}$};
 \draw[proof line] (-1,-1) rectangle (1,1);
 \draw[thick,->,>=stealth] (.75,.75)--(-.75,-.75);
 \node[below] at (0,-1.1) {$\alpha=1$};
\end{scope}
\begin{scope}[xshift=56mm]
 \begin{scope}
  \clip (-1,-1) rectangle (1,1);
  \fill[diagramRegion] (-1,1.86)--(1,-.74)--(1,-2)--(-1,-2)--cycle;
  \fill[diagramFocus] (-1,1.86)--(1,-.74)--(1,-1.03)--(-1,1.57)--cycle;
  \foreach \v in {-1.5,-1,...,1.5}
     \draw[proof guide] (-1,{-1+\v})--(1,{1+\v});
  \draw[proof line] (-1,1.86)--(1,-.74);
  \draw[proof axis] (-.78,-.28)--(-.06,.44);
  \fill (-.05,.45) circle (1.3pt);
 \end{scope}
 \draw[proof line] (-1,-1) rectangle (1,1);
 \node[below] at (0,-1.1) {$x_{j+1}-x_j=v$};
\end{scope}
\end{tikzpicture}
\caption{The reflection on the left takes a pair of knots to the
opposite corner. On the right, the narrow strip along the boundary
of a test contains at most two grid points on each diagonal.}
\label{HSS076}
\end{figure}
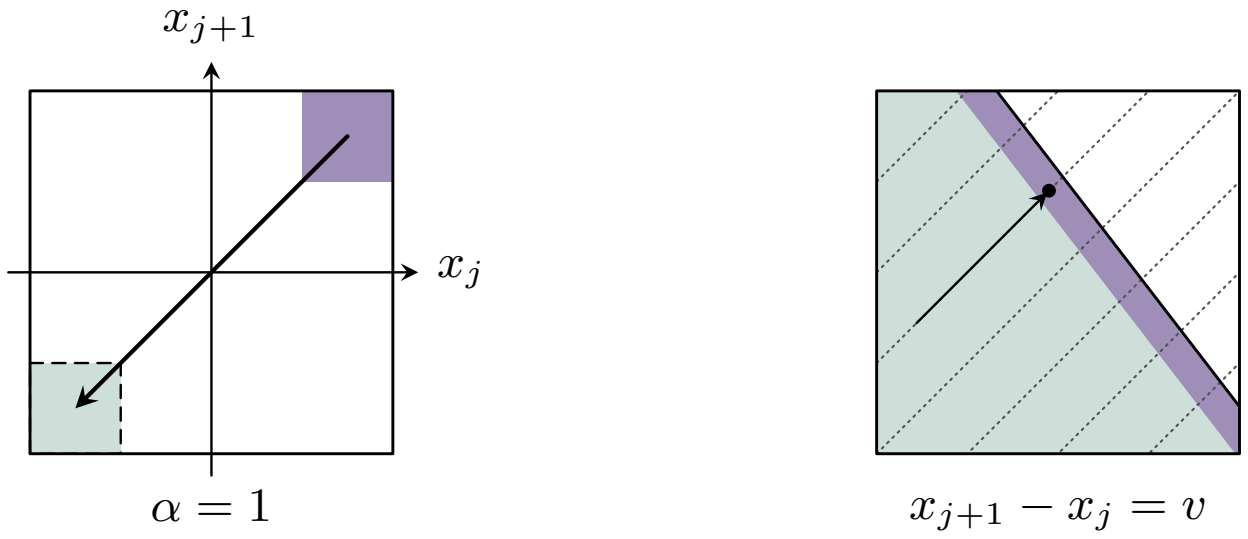

We combine the two estimates by counting colourings of triples.
A group passing all its tests has $2^8$ colours, one of which
is forbidden in the corner. A group contributing to $r$ has
$2^{g-8}$ additional colours. A group failing a test has no
colours. Thus only passing triples can be coloured. The extra
colours give a lower bound in terms of $r$, and the forbidden
colour introduces $h$, which we can compare with $f$ by~\eqref{HSS075}.

With all other coordinates fixed, the mean number of colours of
one occupied group, divided by $2^8$, is at most
\[
 1-\frac1{32\cdot 2^8}+\frac4{B_0}\frac{2^{g-8}}{2^8}
                       =1-2^{-14}.
\]
For a group counted by $f$ the entire corner is forbidden, so the
bound improves to $1-1/32+2^{-14}\leqslant1-2^{-6}$. These estimates
multiply. Indeed, let $w_j$ be the number of colours of group $j$
divided by $2^8$ and $a_j$ the corresponding upper bound on its
mean. Any product $U$ of the other factors is constant when only
the two knots of group $j$ vary, since the knot pairs are disjoint.
Summing first over these two knots gives
$\sum_{\mathcal C}w_jU\leqslant a_j\sum_{\mathcal C}U$.
Iterate this inequality, retaining the original multiplicities.
Thus the number of coloured triples divided by $2^{8m}|\mathcal C|$
is at most
\[
 (1-2^{-6})^f(1-2^{-14})^{m-f}
               \leqslant 2^{-(m+255f)/2^{14}} .
\]
Conversely the number of colourings of any passing triple divided
by $2^{8m}$ is at least
\[
 (1-2^{-8})^h 2^{(g-16)r}
             \geqslant 2^{-h/128+gr/2},
\]
since $(1-2^{-8})^{128}\geqslant1-128\cdot2^{-8}=1/2$ and $g\geqslant32$.
Comparing these counts and using $255f\geqslant128f$, we obtain
\begin{equation}\label{HSS077}
 \sum_{\substack{\text{passing triples}\\\text{in }\mathcal C}}
          2^{(m+gr+128(f-h))/2^{14}}\leqslant|\mathcal C| .
\end{equation}

For each represented record there are at most $2^{O(s)}$ lists.
Each triple $(W_i,x,\varpi)$ has at most $2^{O(s)-n}|\Omega|$
preimages in $\OO$. Indeed, by~\eqref{HSS047} there are at most
$2^{2s-n}|\Omega_0|$ choices of the copy, and
$|\Omega_0|/|\Omega|=\HH^{o(1)}$ by~\eqref{HSS025} and the bound on
the discarded copies in Section~\ref{HSS055}.
Sum~\eqref{HSS077} over the lists and then over the disjoint
record classes. Since $|\mathcal D|=2^n|\OO|/|\Omega|$, we obtain
\[
             \sum_p 2^{(m+gr+128(f-h))/2^{14}}
                             \leqslant 2^{O(s)}|\OO|,
\]
where $p$ runs over the nonexceptional members. There are at least
$(1-H^{-8})|\OO|$ such members. By the arithmetic--geometric mean
inequality, the mean of $m+gr+128(f-h)$ over them is bounded
above by $O(s)$. By~\eqref{HSS075}, the mean of $m+gr$ is at most
$O(s)+O(nH^{-8})=O(s)$.

Summing over the at most three pieces, the two signs and the two
parities bounds the charge of all interior groups, since each
occupied group is counted at least once and each group charged
$g$ contributes to some $r$. The other groups cost at most
$4g=O(s)$. Thus the total charge over nonexceptional members is
$O(s)|\OO|$. Choosing $C$ sufficiently large leaves at most
$|\OO|/20$ members of charge greater than $Cs$. Together with
the exceptional members these account for less than $|\OO|/10$,
which proves the lemma.
\end{proof}

\section{Separating the marks}\label{HSS078}

It remains to obtain three alternating marks at many copies.
By Lemma~\ref{HSS072} we may restrict attention to the nonexceptional
members of $\OO$ satisfying~\eqref{HSS073}. There are at least
$9|\OO|/10$ such members. We still use the full list $\OO$ when
computing fractions. An \emph{incidence} is a pair $(p,e)$ consisting
of one of these members and an index on its list. It carries the
$d$-tight receiving bound chosen in Section~\ref{HSS055}.

We first relate the lists of tests to exchanges. Use the references
in~\eqref{HSS069} and take $R=30D_2$, so that $R/15=2D_2$ in
Lemma~\ref{HSS038}. Suppose an exchange from $q$ to $p$ satisfies
\eqref{HSS065} and is successful with index $e$. At $u=t_r(q)=k+r$,
\eqref{HSS067} gives
\[
      \alpha H_{V_p}(u)\leqslant\tau_e\leqslant\alpha H_{V_q}(u)+2D_2.
\]
By~\eqref{HSS069} and~\eqref{HSS065} both
heights at $u$ are within
$A+D_2+10(N_0+1)R$ of either reference $Z_i$ at that time.
Even after adding $2D_2+4R$ this bound is $A+o(A)<6A/5$.
Thus both references match $e$, as does every reference within
$4R$ of the receiver's. Since $p\notin N_e$, the full record of
$p$ makes $e$ a candidate. The same argument applies at every
eligible member outside $N_e$ with reference within $4R$ of $Z_i(p)$.
In particular, all these members list $e$.

Let $\mathcal R(p)$ denote the set of rows of tests listed at $p$.
For each occupied time group $j$, extend the integer interval from
its least to its greatest test row at $p$ by $h=\lceil50D\rceil$
rows at either end, obtaining $S_j(p)$. For a listed test at row
$r$ we have $|t_r(p)-(k+r)|\leqslant10D$. As $t_r(p)$ is strictly
increasing in $r$, the interval $S_j(p)$ contains at most
$Q+20D+2h+1<2Q$ integers. There are at most $Cs$ occupied groups
by~\eqref{HSS073}, so $|\mathcal R(p)|=O(sQ)$.

At a fixed row the band restriction gives $O(D+1)$ choices each
for the sending level and the level defining $I$. The same estimate
holds for the sum $T$ by $\Delta_*\leqslant11D$. For fixed numerical
data and direction the sets $P_e$ are disjoint. Moreover, a sender
uses only $O(D+1)$ indices per row. Thus the number of indices
listed at $p$, together with those to which $p$ sends on the rows
in $\mathcal R(p)$, is
\begin{equation}\label{HSS079}
                  O(sQ(D+1)^3)=O(D^{11}).
\end{equation}
We shall use $m=\lceil D^{12}\rceil$ as a common upper bound for
this number and $D^2$.

\begin{definition}\label{HSS080}
A \emph{cut} at $p=(\omega,x,\varpi)$ is an integer time
$0\leqslant\tau\leqslant S(X)$ on the ending path in $X$. In the order $\lr$,
left marks are required to have time at most $\tau$ and right marks
time greater than $\tau$. In the order $\rl$ the two requirements
are interchanged. An incidence \emph{violates} a cut if its mark
fails the corresponding requirement.
\end{definition}

For a family $\mathcal A$ of incidences, an order
$\sigma\in\{\lr,\rl\}$ and a member $p=(\omega,x,\varpi)$,
let $I_p^\sigma$ consist of the cuts violated by none of the
incidences of $\mathcal A$ at $p$. Each incidence imposes an upper
or lower bound on $\tau$, so $I_p^\sigma$ is an integer interval,
possibly empty.

For fixed $X,x$ count the distinct receiving bounds of $\mathcal A$
used at members with these data in a single $D_2$-ball of selected
heights. Let $B(\mathcal A)$ be the largest such count over all
$X,x$ and all centres, with $B(\varnothing)=0$. We shall require
\begin{equation}\label{HSS081}
                  B(\mathcal A)\leqslant F\,\frac{|\mathcal A|}{|\OO|}.
\end{equation}
The factor $|\mathcal A|/|\OO|$ allows us to combine families.
Indeed, $B$ is subadditive, so a disjoint union of families satisfying
\eqref{HSS081} also satisfies~\eqref{HSS081}.

\Needspace{6\baselineskip}
\begin{lemma}\label{HSS082}
Suppose that cuts in the same order are prescribed for at least
$|\OO|/5$ of the members under consideration. For all sufficiently
large $\Lambda$, there is a nonempty family $\mathcal A$ satisfying
\eqref{HSS081} all of whose incidences violate the prescribed cuts.
\end{lemma}
\begin{proof}
Suppose otherwise along a subsequence. Retain the members with
prescribed cuts and write $M^*=(x_p^*,y_p^*)$ for the vertex at
the cut of $p$. An exchange well before or well after both cuts
will give a violation in one of its two directions. We shall pair
members so as to exclude exchanges between the cuts, even when
the two members exchanging belong to different pairs.

Divide the nonnegative rows into blocks of $2Q$ consecutive rows,
block $l$ consisting of $2Ql\leqslant r<2Q(l+1)$. Call the block
containing $y_p^*$ the \emph{cut block} of $p$ and write its number
in $L$ binary digits, most significant first. This is possible since
$y_p^*<H\leqslant 2^L$. For every occupied group $j$ consider each block
numbered from $0$ to $2^L-1$ meeting $S_j(p)$, except for the cut
block. Charge $\omega_j(p)$ to the first bit at which its number
differs from that of the cut block. Each $S_j(p)$ meets at most
two blocks, so by~\eqref{HSS073} the total charge is at most $2Cs$.

In the number of the cut block keep the bits of charge at least $g$
and replace the others by blanks. This gives a pattern with at most
$2Cs/g$ specified bits. We allow two members to be paired if they
have the same pattern, different cut blocks, and
\begin{equation}\label{HSS083}
 J(p)=J(q),\qquad x(p)=x(q),\qquad \norm{H_{V_p}-H_{V_q}}\leqslant2D_2 .
\end{equation}
Consider the bits $i=1,\ldots,L$ in this order. At bit $i$ form
a maximal collection of disjoint allowed pairs among the unpaired
members whose block numbers first differ at $i$. This bit is blank
at both members of the pair, and hence has charge less than $g$
at each. Give the pair the label $J_1=(0,J,I_0)$, where $I_0$
is the interval of rows in all blocks having the common prefix
of length $i-1$. Its two halves, corresponding to bit $0$ and
bit $1$, specify the two sides of the pair. Each member left
unpaired takes its cut block as $I_0$ and receives the singleton
label $J_1=(1,J,I_0,M^*)$.

Although the partners have the same $x$, two members of different
pairs with the same label need not have the same $x$. We now
ensure agreement at the knots which will be used in comparing
them. For each pair and each time group $j$ occupied at either
member, call the knots in $\K\cap\{j-1,j,j+1,j+2\}$ \emph{relevant}.
Mark those in $\K\cap\{j,j+1\}$ if the group contributed to the
first differing bit at that member. Each member has at most $Cs$
occupied groups and fewer than $g$ contributing to this bit.
Consequently each pair has at most $8Cs$ relevant knots and
fewer than $4g$ marked knots.

Consider words with $L$ binary positions and one position for
each knot, the latter with alphabet $\G$ of size $q$. A pair or
singleton prescribes its pattern, blanks included, on the binary
positions. A pair also prescribes its common $x$ at the marked
knots and blanks at the remaining relevant knots. All other knot
positions are unrestricted.

At a position with $a$ letters allow $ag$ additional symbols, all
representing a blank. A prescribed letter therefore occupies
a fraction $1/[a(g+1)]$ of the choices, and a blank a fraction
$g/(g+1)$. Each request is met by at least the following fraction
of all words,
\begin{equation}\label{HSS084}
 [2(g+1)]^{-2Cs/g}[q(g+1)]^{-4g}(1+1/g)^{-L-8Cs}=2^{-O(\LL)} .
\end{equation}
Indeed, $\log q=O(g)$, $\log(g+1)=O(\sqrt g)$ and
$(1+1/g)^g\leqslant\sum_{i=0}^g1/i!\leqslant3$. Since $L\leqslant s$ and
$g=\lfloor\sqrt W\rfloor$, the logarithm of the reciprocal is
$O(s/\sqrt g+g^2)=O(\LL)$. Counting pairs consisting of a member
and a word meeting its request, we find a word serving at least
the fraction in~\eqref{HSS084} of the members. Retain these
members. Each pair stays intact. All retained members have the same
pattern. A knot marked in one pair and relevant to another must
be marked in both and have the same value, since a prescribed
letter and a blank are incompatible.

Fix $X,x,J$ and a $D_2$-ball of selected heights. All pairs meeting
these conditions and splitting at bit $i$ have the same prefix of
length $i-1$. Otherwise their members in the ball were still free
at the first bit at which their prefixes differed, and these two
members could have been paired then by~\eqref{HSS083}. This contradicts
maximality at that bit. Likewise all singletons under consideration
have the same cut block. Thus there are at most $L$ possible pair
prefixes and $2Q$ possible singleton rows. For each such row
the cut times differ by at most $8D$ by~\eqref{HSS057} with equal
second coordinates. Since row and time determine $M^*$, summing
over $J$ by~\eqref{HSS058} gives, for fixed $X,x$,
\begin{equation}\label{HSS085}
     \N_{D_2}(J_1)\leqslant 2^{O(\LL)}\big(L+2Q(8D+1)\big)=2^{O(\LL)}.
\end{equation}

For a paired label let $r_0$ be the first row of the second half
of $I_0$. For a singleton label put $r_0=y_p^*+1$. We prescribe
the receiving side as follows, where left and right refer to the
order $\prec$, independently of the halves of $I_0$.
\begin{equation}\label{HSS086}
  \begin{array}{c|cc}
                     &r<r_0&r\geqslant r_0\\ \hline
           \lr&\text{right}&\text{left}\\
           \rl&\text{left}&\text{right}
  \end{array}
\end{equation}
Consider an exchange at row $r$ satisfying~\eqref{HSS065} and
successful in both directions, either between opposite sides of
one paired label or within a singleton label. We claim that the
chosen receiver violates its cut. For a singleton label both paths
visit $M^*$. By the common vertex observation in
Section~\ref{HSS055} the receiving mark is strictly before $M^*$
for $r<r_0$ and strictly after $M^*$ otherwise. The claim follows
from~\eqref{HSS086}.

For a paired label we show that $[r-h,r+h]\cap I_0=\varnothing$.
Suppose that an integer $z$ belongs to the intersection. The two
members have cuts in opposite halves of $I_0$. Denote by $p$ the
member whose cut is in the half opposite $z$, and by $q$ the other
member (Figure~\ref{HSS087}). At each member take a listed test
witnessing success in the direction in which that member receives.
If the test at $p$ belongs to group $j$, then $z\in S_j(p)$.
The block of $z$ therefore contributed
$\omega_j(p)$ to the first differing bit of the pair containing $p$.
As the total charge at that bit is less than $g$, every test in
this group has slack greater than $A/B_0$.

\begin{figure}[htbp]
\centering
\begin{tikzpicture}[proof diagram,x=1cm,y=1cm]
\fill[diagramRegion] (0,-.25) rectangle (5,.25);
\fill[diagramFocus!65] (5,-.25) rectangle (10,.25);
\draw (0,0)--(10,0);
\foreach \v in {0,5,10} \draw (\v,-.27)--(\v,.27);
\node[below] at (5,-.27) {$r_0$};
\node[above] at (2,.26) {next bit $0$};
\node[above] at (8.1,.26) {next bit $1$};
\foreach \v/\t in {1.8/y_p^*,8.4/y_q^*}{
\fill (\v,0) circle (1.7pt) node[below=7pt] {$\t$};}
\draw[densely dashed] (5.85,-.35)--(5.85,1.02);
\fill (5.85,0) circle (1.7pt) node[below=9pt] {$z$};
\draw[thick,|-|] (4.65,.89)--(6.55,.89) node[midway,above] {$S_j(p)$};
\end{tikzpicture}
\caption{The cut at $p$ and the row $z\in S_j(p)$ lie in opposite
halves of $I_0$. Their block numbers first differ at the bit
corresponding to this division.}\label{HSS087}
\end{figure}
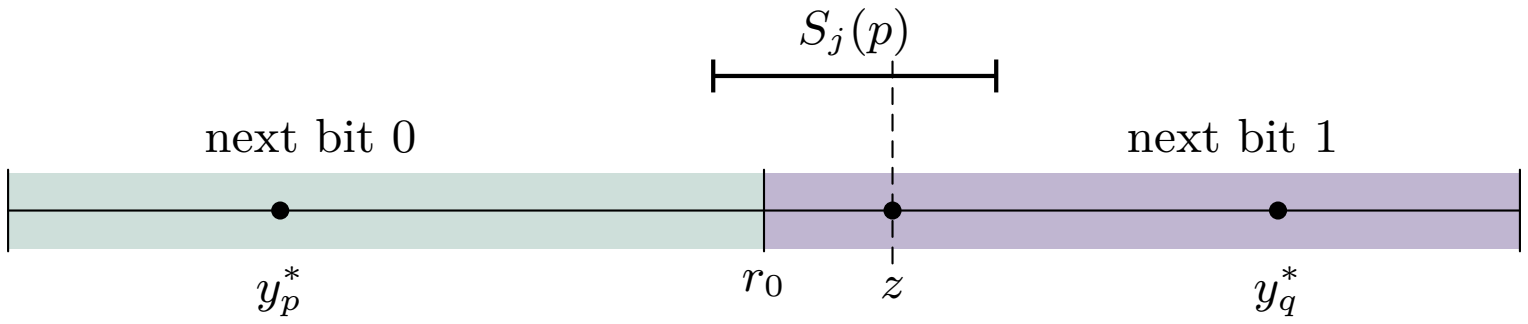

The test at $p$ uses time $u=t_r(q)$ and that at $q$ uses time
$t_r(p)$. These differ by at most $10D<Q$ by~\eqref{HSS057}, so
their group numbers differ by at most one. Thus every knot in
$\K$ used at $u$ is marked for the pair containing $p$ and
relevant to the pair containing $q$. The remaining knot values
are zero. It follows that $\Psi_{x(p)}(u)=\Psi_{x(q)}(u)$ even
if $p$ and $q$ have different partners. Hence by~\eqref{HSS067},
\eqref{HSS069} and~\eqref{HSS065}, the slack at $p$ satisfies
\[
 \begin{aligned}
 \tau_e-\alpha H_{V_p}(u)
 &\leqslant 2D_2+\big|H_{V_q}(u)-H_{V_p}(u)\big|\\
 &\leqslant 2D_2+\norm{Z_p^\circ-Z_q^\circ}
 \leqslant 2D_2+10(N_0+1)R<A/B_0 ,
 \end{aligned}
\]
a contradiction. This proves the disjointness. The receiving mark
is within $30D$ rows of $r$ by the estimate preceding~\eqref{HSS059}.
It must therefore lie strictly before both cuts if $r<r_0$ and
strictly after both otherwise. This proves the claim in the paired
case as well.

To complete the proof we use Lemma~\ref{HSS038} to show that if the
violations found in this way do not give~\eqref{HSS081}, then in
a suitable product too few pairs can exchange. In each piece $i$
partition the retained members by their record $c_i$, label $J_1$
and side, and denote this partition by $\F_i$. The selected
heights in one record class are within $A+D_2<D_1$ of a common
reference. By~\eqref{HSS058} at most $M2^{O(\LL)}=\HH^{o(1)}$
labels $J$ occur in the class. The possible prefixes and cut
vertices contribute at most $H^{O(1)}$ further choices. The
retained fraction is $\HH^{-o(1)}$ by~\eqref{HSS084} and
$\Omega$ has fraction $\HH^{-o(1)}$ in $\Omega_0$.

For each index $e$ of piece $i$ and every full $c_i$-class $C$ in
$\OO$, we have $\dens_C(N_e)\leqslant\HH^{-2}$ by definition.
Applying~\eqref{HSS056} and
the same restriction and subdivision argument to the $N_e$, we
see that the mean of the largest rare fraction in a part, weighted
by its size and including the $N_e$, is at most
\[
                   \HH^{o(1)}(\HH^{-4}+\HH^{-2})=\HH^{-2+o(1)}.
\]
Thus only an $o(1)$ fraction of the retained members lie in a bad
part in any piece, with threshold $\delta=\HH^{-1}$ as in
Section~\ref{HSS055}.

In each label match the two sides by the original pairs, using
the identity for a singleton label. Split each piece at $r_0$
when necessary, with the receiver prescribed by~\eqref{HSS086}.
The references satisfy~\eqref{HSS064} by~\eqref{HSS069}
and~\eqref{HSS083}, and $10(N_0+1)R\leqslant D$.

For every exchange across the two lists of a label satisfying
\eqref{HSS065} and successful in both directions, choose one
successful index in the designated direction. Within each piece
write $E(p)$ for the set of chosen indices received by $p$ and
$E_q$ for the set sent by $q$. All the incidences $(p,e)$ so
obtained violate the cuts. For a fixed piece $i$, let $Y$ be the
list on one side of a fixed label $J_1$. For $p\in Y$ and $q$ on
the opposite side we have
\begin{equation}\label{HSS088}
 |E_q|\leqslant m,\qquad
 \card{\{e\in\!\!\bigcup_{\substack{y\in Y\\
                \norm{Z_i(p)-Z_i(y)}\leqslant4R}}E(y):
                                 p\in P_e\setminus N_e\}}\leqslant m .
\end{equation}
Indeed, success in the reverse direction puts the row in
$\mathcal R(q)$. For the second bound, $p$ and $y$ have the same
label $J$, so $p\in P_e$ implies that $p$ is eligible for $e\in E(y)$.
The observation at the beginning of this section therefore puts
every such index with $p\notin N_e$ on the list at $p$. Both
inequalities now follow from~\eqref{HSS079}.

Apply Lemma~\ref{HSS038} separately on each side of each label in
piece $i$, restricting to the good parts of $\F_i$. Take
$z=Z_i$, $V_e=P_e$ and the lists $E(p)$, so~\eqref{HSS035} is
precisely the second inequality in~\eqref{HSS088}. The row
orders agree on each level $k_r$ by~\eqref{HSS009}. In a ball
of radius $R$ the selected heights differ by at most $2A+3R\leqslant3D$,
giving at most $10D+1\leqslant m$ levels per row by~\eqref{HSS057}.

Here we use $h$ in the sense of Lemma~\ref{HSS038}, taking
$h=\lfloor\HH^{1/3}\rfloor$. This exceeds every fixed power of
$m=\HH^{o(1)}$ for large $\Lambda$. A member belongs to only
$H^{O(1)}$ rare sets, since it determines one point, one cell per
ordinary index and at most one $N_e$ for each $\mu,r,k,j,T$.
For any good part $c$, at most $H^{O(1)}\delta|c|\leqslant |c|/h^2$
members of $c$ share a rare set with the given member, whether
or not it belongs to $c$. This verifies the remaining hypothesis.

For each member choose one unaccepted incidence in any piece if
there is one outside the exceptions of
Lemma~\ref{HSS038}\textup{\ref{HSS039}}. Let
$\mathcal A$ consist of the incidences so chosen. For fixed $X,x$,
subtracting $\Psi_x$ from the centre of a $D_2$-ball puts its
members in a $Z_i$-ball of radius $2D_2=R/15$ by~\eqref{HSS069}.
There are $2^{O(\LL)}$ labels by~\eqref{HSS085}, at most
$m^{O(1)}$ unaccepted indices per label, side and piece, and
$\poly D$ bounds per index. Thus $B(\mathcal A)\leqslant2^{O(\LL)}$.
Since every chosen incidence violates its cut, our supposition
gives
\[
                  |\mathcal A|/|\OO|\leqslant 2^{O(\LL)}/F
\]
even if $\mathcal A$ is empty. By~\eqref{HSS084} this accounts
for at most a fraction $2^{O(\LL)-\Lambda\LL}=o(1)$ of the retained
members.

Declare exceptional the members just chosen, the exceptions in
either part of Lemma~\ref{HSS038}, and the members of bad original
parts in any piece. By uniformity in that lemma their total fraction
is $o(1)$. Extend each numbered partition by the bad parts and use
arbitrary interval divisions at exceptional members. Since the two
sides of every label have equal size, averaging gives a label in
which the exceptional fraction is $o(1)$ on each side.

Every incidence in $E(p)$ at a nonexceptional receiver $p$ is
accepted. On interval $j$ of piece $i$, its part $A=F_j(p)$
therefore satisfies
\[
 \begin{aligned}
 \dens_A(T)&\leqslant 1/h\leqslant\delta^{1/4} &&(T\text{ rare}),\\
 \dens_A(P_e)&\leqslant m^{-5} &&(e\in E(p),\ r(e)\text{ in interval }j).
 \end{aligned}
\]
Intersect the three intervals with each range, preserving their
numbers even when some intersections are empty. Use $\F_i$ for
the senders and $F_j$ for the receivers in Lemma~\ref{HSS049}.
By Lemma~\ref{HSS063} and the argument
following~\eqref{HSS065}, a
fraction bounded away from zero of the
resulting product consists of nonexceptional pairs exchanging in
the indicated interval and succeeding in both directions. For each
fixed sender $q$, these pairs use at most $m$ indices
by~\eqref{HSS088}. For each such index $e$ there is
a nonexceptional receiver in the product using $A$ on interval $j$. The
corresponding $P_e$ therefore occupies at most $m^{-5}$ of $A$.
Summing first over the indices and then over the senders bounds
the fraction by $m\cdot m^{-5}=o(1)$, a contradiction.
\end{proof}

\begin{proof}[Proof of Lemma~\ref{HSS024}]
We have already proved $W>W_0$ in Section~\ref{HSS055}. Choose
an inclusion-maximal family $\mathcal A$ satisfying~\eqref{HSS081}.
Such a family exists by finiteness, since the empty family qualifies.
For either order $\sigma$, fewer than $|\OO|/5$ members $p$ under
consideration have $I_p^\sigma\ne\varnothing$. Otherwise
prescribe a cut from this interval at each such member. By
Lemma~\ref{HSS082} there is a nonempty family of incidences
violating the prescribed cuts and satisfying~\eqref{HSS081}.
It is disjoint from $\mathcal A$, so their union contradicts
maximality.

At least $(9/10-2/5)|\OO|=|\OO|/2$ members therefore admit neither
order. Each has three alternating marks in $\mathcal A$. Indeed,
if opposite marks coincide, use one of them as both the first and
the third mark. Otherwise read the marks in order. If their sides
changed at most once, a cut would separate them in one order or
the other, since all marks are interior.

By~\eqref{HSS079}, $|\mathcal A|\leqslant m|\OO|$. Consequently
$B=B(\mathcal A)\leqslant mF\leqslant F^2$, as $\log m=O(\LL)$.
Fix a grid vector $x$ for which at least half the members of
$\Omega\times\mathcal P$ have alternating triples. Each copy occurs
$|\mathcal P|$ times, so at least half the copies in $\Omega$ are
represented. Choose one triple for each represented copy. Allowing
for the deletions in Section~\ref{HSS055}, the resulting sublist
$\Omega'$ satisfies
\[
                 |\Omega'|\geqslant|\Omega|/2\geqslant|\Omega^{\rm init}|/4 .
\]
All the triples use the same $x$. Thus for fixed $X$ in one
$D_2$-ball they use at most $B\leqslant F^2$ distinct bounds, as required.
\end{proof}

\section{Proof of the~\ref{HSS002}}\label{HSS089}

Suppose that~\eqref{HSS021} holds along the sequence chosen in
Section~\ref{HSS007}. Fix $\Lambda$ sufficiently large and
take $t,\Omega_0$ from Lemma~\ref{HSS024}. We start with
$W=L$, $\Omega=\Omega_0$ and $X=P$ at every copy. Then
$E(P)\leqslant\chi-2<D$ and $M=1$, so both inequalities in~\eqref{HSS025}
hold.

Whenever $W>W_0$, retain the copies receiving triples in
Lemma~\ref{HSS024} and give each of them the set $X'$ of
underlying points in its group, as at the end of
Section~\ref{HSS007}. The excess is now at most $D_1$.
A $D_2$-ball is contained in a $D_1$-ball with the same centre,
so it meets at most $M$ old sets and at most $F^6$ new sets for
each old set. On replacing $W$ by $3W/4$, the first inequality
in~\eqref{HSS025} therefore holds again. Since at least a quarter
of the copies remain, the left side of the second inequality
increases by a factor of at most $4F^6$.

We verify that this second inequality holds up to and including
the first value $W\leqslant W_0$. This value exceeds $3W_0/4$. Over
the preceding steps the values of $W$ decrease geometrically,
and the values of $W^{-1/4}$ decrease geometrically when read
in reverse order. Hence
\[
 \sum_W W\leqslant4L,\qquad
 \sum_W W^{-1/4}\leqslant
             \frac{W_0^{-1/4}}{1-(3/4)^{1/4}}.
\]
The total increase in the logarithm of $M|\Omega_0|/|\Omega|$
is thus at most
\begin{equation}\label{HSS090}
 \begin{aligned}
 \sum_W(2+6\Lambda\LL)
 & = O\bigl(\Lambda L+\Lambda s/W_0^{1/4}\bigr)\\
 & = O(s/K_0+s/\Lambda^3)<\frac{\log\HH}{\sqrt\Lambda},
 \end{aligned}
\end{equation}
where we used $s\geqslant\Lambda K_0L$, $W_0=\Lambda^{16}$ and
$\log\HH=s/\Lambda^2$. This bound applies to every initial segment
of the iteration. Thus Lemma~\ref{HSS024} applies also at
the first value $W\leqslant W_0$, contradicting its conclusion $W>W_0$.

It follows that there is an absolute constant $C>0$ such that
\[
\log|P|\leqslant\chi(P)+C\log(\chi(P)+2).
\]
Returning to the original meaning of $n$, if $P$ contains no $n$ points in convex position,
then $\chi(P)\leqslant n-1$ and $|P|\leqslant2^{n-1}(n+1)^C$. Consequently,
\[
\ES(n)\leqslant\lfloor2^{n-1}(n+1)^C\rfloor+1\leqslant 2^{n+O(\log n)}.
\]
This completes the proof of the~\ref{HSS002}.

\section*{AI Use Declaration}
Building on the ideas of geometric reduction and adaptive selection of lattice paths that we developed in~\cite{HSS},
we provided ChatGPT with several hints concerning sweeps, complementary bounds, and alternating marks.
These ideas had emerged from discussions among the three authors beginning last year,
including those held during the Erd\H{o}s--Szekeres seminar in the spring semester of 2026.
Following extensive interactions with ChatGPT 6.3 Astra, we obtained a draft of a proof
reducing the error term from $O(n^{1/3})$ to $O(\log n)$. We subsequently verified the proof
independently and rewrote the draft to make the arguments accessible to the mathematical community.


\begin{thebibliography}{9}
\bibitem{ES35} P.~Erd\H{o}s and G.~Szekeres,
\emph{A combinatorial problem in geometry},
Compositio Math. \textbf{2} (1935), 463--470.

\bibitem{ES60} P.~Erd\H{o}s and G.~Szekeres,
\emph{On some extremum problems in elementary geometry},
Ann. Univ. Sci. Budapest. E\"otv\"os Sect. Math. \textbf{3--4} (1960/61), 53--62.

\bibitem{HMPT} A.~F.~Holmsen, H.~N.~Mojarrad, J.~Pach, and G.~Tardos,
\href{https://doi.org/10.4171/JEMS/1000}{\emph{Two extensions of the Erd\H{o}s--Szekeres problem}},
J. Eur. Math. Soc. \textbf{22} (2020), 3981--3995.

\bibitem{HSS} Y.~Hu, G.~Shao, and G.~Shen,
\href{https://arxiv.org/abs/2611.29344v4}{\emph{A new upper bound for the Erd\H{o}s--Szekeres conjecture}},
arXiv:2611.29344v4 (2026).

\bibitem{MS} G.~Moshkovitz and A.~Shapira,
\href{https://doi.org/10.1016/j.aim.2014.06.008}{\emph{Ramsey theory, integer partitions and a new proof of the Erd\H{o}s--Szekeres theorem}},
Adv. Math. \textbf{262} (2014), 1107--1129.

\bibitem{NY} S.~Norin and Y.~Yuditsky,
\href{https://doi.org/10.1007/s00454-016-9778-2}{\emph{Erd\H{o}s--Szekeres without induction}},
Discrete Comput. Geom. \textbf{55} (2016), 963--971.

\bibitem{Suk} A.~Suk,
\href{https://doi.org/10.1090/jams/869}{\emph{On the Erd\H{o}s--Szekeres convex polygon problem}},
J. Amer. Math. Soc. \textbf{30} (2017), 1047--1053.

\end{thebibliography}
\end{document}